\documentclass[11pt]{article}
\usepackage[T1]{fontenc}
\usepackage{lmodern,amsmath,amssymb,amsthm,mathtools}
\usepackage[margin=1in]{geometry}
\usepackage{microtype,booktabs,longtable,array,enumitem}
\usepackage[numbers,sort&compress]{natbib}
\usepackage[colorlinks=true,linkcolor=blue,citecolor=blue,urlcolor=blue]{hyperref}
\hypersetup{pdftitle={A new upper bound for diagonal Ramsey numbers R(n,n)},
  pdfauthor={Guantao Chen, Qiong Fan, Chunxiang Wang}}
\setlist{topsep=4pt,itemsep=3pt}
\newtheorem{theorem}{Theorem}
\newtheorem{lemma}{Lemma}

\newtheorem{claim}{Claim}[section]
\theoremstyle{remark}
\newtheorem*{remark}{Remark}
\newenvironment{claimproof}{%
  \begingroup%
  \begin{proof}[Proof of Claim~\theclaim]}{\end{proof}\endgroup}

\newcommand{\E}{\mathbb E}

\newcommand{\ceil}[1]{\left\lceil#1\right\rceil}
\newcommand{\floor}[1]{\left\lfloor#1\right\rfloor}

\title{A new upper bound for diagonal Ramsey numbers $R(n, n)$}
\author{%
Guantao Chen\thanks{\protect\raggedright Department of Mathematics and Statistics,
Georgia State University, Atlanta, GA 30303, USA.
\protect\newline E-mail:~\texttt{gchen@gsu.edu}.}
\and
Qiong Fan\thanks{\protect\raggedright School of Mathematics and Statistics,
Central China Normal University, Wuhan, China.
\protect\newline E-mail:~\texttt{xfanqiong@ccnu.edu.cn}.}
\and
Chunxiang Wang\thanks{\protect\raggedright Corresponding author.
School of Mathematics and Statistics, Central China Normal University, Wuhan, China.
\protect\newline E-mail:~\texttt{wcxiang@mail.ccnu.edu.cn}.}
}
\date{}
\begin{document}
\maketitle

\begin{abstract}
We prove by a computer-assisted argument that the diagonal Ramsey
number $R(n,n)$ is less than $2.96777^n$ for all sufficiently large
$n$, improving the bound $2.9710892^n$ in the second version of
this paper.

Starting with two copies of the vertex set of a red--blue complete
graph, we choose a vertex in their intersection. We restrict the
first set to its red neighbors or the second to its blue neighbors.
A single piecewise linear bound for unequal clique orders controls
the two remaining sets. Near the diagonal we perturb the two
independent scores in turn by Gaussian noise. The two comparisons
give a sharper lower bound for the same expected minimum.
Truncating the common change of measure on a Poisson window then
allows us to combine the savings from both sets. Under Grenfell's
common law and local Gaussian translation estimates, the same bound
for unequal orders gives $R(n,n)<2.95674^n$ for all sufficiently
large $n$.
\end{abstract}



\section{Introduction}

The Ramsey number $R(k,\ell)$ is the least $N$ such that every
red--blue edge coloring of $K_N$ contains a red $K_k$ or a blue
$K_\ell$. We have $R(k,\ell)=R(\ell,k)$ and $R(1,\ell)=R(k,1)=1$.
All logarithms are natural.

Erd\H{o}s and Szekeres~\cite{ES1935} proved
$R(k,\ell)\le\binom{k+\ell-2}{k-1}$, which gives $R(n,n)\le4^n$.
After the subexponential improvements of Conlon~\cite{Conlon2009}
and Sah~\cite{Sah2023}, Campos et~al.~\cite{CGMS2026} were the
first to reduce the exponential base below $4$. Gupta
et~al.~\cite{GNNW2026} obtained the bound $(3.7992\ldots)^{n+o(n)}$.
Lu and Wang~\cite{LuWang2026} and Zhao et~al.~\cite{ZBS2026}
lowered the base to $3.69507$ and $3.4986238$, respectively.
In the first version of this paper~\cite{CFWv1} we obtained the
base $3.4451$ by taking successive blue neighborhoods in one set
while keeping the other fixed.

Tanaka~\cite{Tanaka} and Grenfell~\cite{Grenfell} considered two
simultaneous neighborhoods. Sukhatankar~\cite{Sukh} assigned a
price to each red or blue step and reported an upper bound of
$2.9921$ for $\limsup_{n\to\infty}R(n,n)^{1/n}$.
A pair of prices can serve several ratios of the target orders.
By combining such pairs, Grenfell obtained the bounds $2.982453$
in version~3 of~\cite{Pool} and $2.9805298$ in
version~4~\cite{PoolIV}. We use the price tables of version~3.
In a separate preprint Grenfell~\cite{Gauss} proposed the bound
$e^{1.087240}<2.9660764$ using Gaussian translations.

The second version of this paper~\cite{CFWv2} gave the upper bound
$e^{1.088928619100}<2.9710892$. We improve it without using the
translation estimates.

\begin{theorem}\label{thm:main}
We have $\limsup_{n\to\infty}R(n,n)^{1/n}\le e^{1.087810769065}<2.96777$.
In particular, $R(n,n)<2.96777^n$ for all sufficiently large $n$.
\end{theorem}

\begin{remark}[Gaussian translations]
Assume the common law and the local comparisons of
Grenfell~\cite[Theorem~4.1 and Sections~5--7]{Gauss}, version~1.
In particular, the translated ordinary and regular tests and the
untranslated ordered test must use the same conditional color
probabilities. Under these assumptions,
$\limsup_{n\to\infty}R(n,n)^{1/n}\le e^{1.084087293140}<2.95674$.
The proof is given in Appendix~\ref{app:translations}.
\end{remark}

Each step changes one target order. We first prove
$\log R(k,\ell)\le(k+\ell)F(\ell/(k+\ell))+O(1)$ for one symmetric
piecewise linear function $F$. After $r$ red steps and $s$ blue
steps, the two remaining sets have target orders $(k-r,\ell)$ and
$(k,\ell-s)$. We choose two affine majorants of $F$ whose coefficients
of $r$ and $s$ cancel the prices paid for the steps
(Sections~\ref{sec:plans} and~\ref{sec:descent}).

The main issue is to justify the prices. If a proposed pair fails,
the limit argument of~\cite{Sukh,Pool} gives two random scores and
a common choice of color (Section~\ref{sec:limit}). The two tests
for this color give upper bounds that we contradict by estimating
the expected minimum of two weighted exponentials from below.
Claim~\ref{cl:rotation} controls the error in interpolating the
regular cost between densities. The quadratic estimates in
Section~\ref{sec:gauss} allow us to truncate the common change
of measure and retain a saving in each column
(Claim~\ref{cl:truncate}).

Section~\ref{sec:finish} gives the resulting function $F$.
To improve on the exponent $2F(1/2)$ we keep $F$ for the remaining
orders and change the prices in the initial diagonal application.
Two Gaussian perturbations sharpen the quadratic estimate, and we
combine both savings in Section~\ref{sec:diagonal}.
Appendix~\ref{app:replay} gives the data and the finite checks.

\section{A bound for two neighborhoods}\label{sec:plans}

Let $H$ be a complete graph with a red--blue edge coloring.
For $i\in\{R,B\}$ let $N_i(v)$ denote the neighborhood of $v$ in
color $i$. For nonempty $W\subseteq V(H)$ put
$d_i(v,W)=|N_i(v)\cap W|/|W|$. If $v\in W$, then
$d_R(v,W)+d_B(v,W)=1-1/|W|$. We say that $W$ \emph{avoids}
$(k,\ell)$ if $H[W]$ contains neither a red $K_k$ nor a blue $K_\ell$.

Start with $Y=Z=W$. At each step choose a \emph{pivot}
$v\in Y\cap Z$. A red step replaces $Y$ by $Y\cap N_R(v)$ and
leaves $Z$ fixed. A blue step replaces $Z$ by $Z\cap N_B(v)$ and
leaves $Y$ fixed. We call any finite sequence of steps, including
the empty sequence, a \emph{walk}.

\begin{claim}\label{cl:walk}
If $W$ avoids $(k,\ell)$, then after $r$ red steps and $s$ blue
steps, $Y$ avoids $(k-r,\ell)$ and $Z$ avoids $(k,\ell-s)$ whenever
both sets are nonempty.
\end{claim}
\begin{claimproof}
Each red pivot is joined in red to all earlier red pivots and
to every vertex still in $Y$. Indeed, every later pivot belongs to
the current $Y$, and this set can only decrease. Thus the red pivots
form a red clique, and adjoining them to a red $K_{k-r}$ in $Y$
would give a red $K_k$ in $W$. Any blue $K_\ell$ in $Y$ would
already lie in $W$. The same argument for the blue pivots shows
that $Z$ avoids $(k,\ell-s)$. Nonemptiness gives $r\le k-2$ and
$s\le\ell-2$, since one more vertex can be added to each pivot
clique in its own color.
\end{claimproof}

A \emph{plan} consists of weights $w>0$, $u\ge0$, degree thresholds
$p,q\in(0,1)$ and pivot prices $a,c\ge0$. We call $Y$ and $Z$ the
red and blue \emph{columns}. Their weights are $1$ and $u$.
The weight $w$ accounts for the number of eligible pivots. If $u=0$, the blue
degree condition is omitted,
but a blue pivot still costs $c$.

We call the plan \emph{admissible} if the following holds.
Fix $0<f\le1$, $0<t_0<1$ with $q+2t_0\le1$, and $\epsilon>0$.
Let $N=k+\ell$ be sufficiently large, where $k,\ell$ are positive
integers, and let $W$ be a nonempty set avoiding $(k,\ell)$.
Suppose that at least $f|W|$ vertices $v\in W$ satisfy
$d_R(v,W)\ge p+2t_0$ and, if $u>0$, $d_B(v,W)\ge q+2t_0$.
Then
\[
 (1+w+u)\log|W|
 \le \max_{\text{walks}}\{\log|Y|+u\log|Z|+ar+cs\}
                  +\epsilon N-w\log f ,
\]
where the maximum includes the empty walk and is taken only over
walks ending with both sets nonempty. The lower bound on $N$ may
depend on the plan, $f,t_0,\epsilon$, and is uniform in $k,\ell,W$.

We use this form of the priced maximum argument of
\cite[pp.~2--3]{Pool} to choose the two affine majorants after
the prices have been fixed. We write $\mu_1=1/w$, $\mu_2=u/w$,
$A_1=a/w$ and $A_2=c/w$.

We next derive admissibility from the estimate at a maximizing
walk in Sukhatankar's descent~\cite[Sections~2--4]{Sukh}.

Fix an integer $m>0$ with $wm>\max\{1,u\}$ and a number $\delta>0$.
In a column $U$ of weight $\omega>0$ and threshold $p_0$, choose
a probability vector $\nu$ on $U$ and a shift $\beta\in[0,1]$.
For $i\in Y\cap Z$, let $m_i$ be the $\nu$-mass of the neighbors
of $i$ in the color of the column. The column contributes the
factor $[\beta(m_i-p_0-\beta)_+]^m$ to row $i$, where
$z_+=\max\{z,0\}$.
For the inactive column ($u=0$), choose only the shift $\beta$
and use $m_i=1$. Let $S$ be the sum over
$i\in Y\cap Z$ of the products of the two row factors.
A column is active if its weight is positive. Set
$\Psi=S\prod_{\text{active columns}}\|\nu\|_h^{-m}|\operatorname{supp}\nu|^{-\delta}$,
where each factor uses its own $\nu$ and $h=wm/(wm-\omega)$.

A \emph{priced maximum} is a choice with $\Psi>0$ such that every
continuation by $r'$ red and $s'$ blue steps, with any new column
choices, satisfies $\Psi'\exp((ar'+cs')/w)\le\Psi$. Taking the empty
continuation includes maximization over the column
choices at the current pair of sets.

We say that the plan satisfies the \emph{row estimate} if, for
every $\xi,\gamma>0$ and all sufficiently large $N$, we can choose
$m\le\gamma N$ and $0<\delta\le\xi$ as above so that $S\le e^{\xi N}$ at every
priced maximum on subsets of any nonempty $W$ avoiding
$(N,N)$ with $\log|W|\le N$. The \hyperref[pt:sources]{source
references in Appendix~\ref*{app:replay}} specify how
\cite{Sukh,Pool} yield this estimate.

\begin{lemma}\label{lem:transfer}
Every plan satisfying the row estimate is admissible.
\end{lemma}
\begin{proof}
Fix $f,t_0,\epsilon$ as in the definition of admissibility and put
$\xi=\epsilon/(4w)$ and $\gamma=\xi/(1+4|\log t_0|)$.
A nonempty $W$ avoiding $(k,\ell)$ also avoids $(N,N)$ and
satisfies $\log|W|\le N\log 2\le N$ by the binomial bound.
Choose $m,\delta$ from the row estimate. Let $D$ bound the
expression in braces in the definition of admissibility.

At the empty walk use the uniform probability vectors and both
shifts equal to $t_0$. The condition $q+2t_0\le1$ suffices for the
inactive column. Each eligible vertex contributes at least $t_0^{4m}$.
Since $-wm\log\|\nu\|_h=\omega\log |W|$ for the uniform vector,
the objective $\Psi_0$ there satisfies
\[
 w\log\Psi_0\ge (1+w+u)\log|W|+w\log f+
                   4wm\log t_0-2w\delta\log|W|.
\]
In particular, $\Psi_0>0$. Maximize $\Psi\exp((ar+cs)/w)$ over
all walks and column choices. The maximum exists. Each pivot
leaves the intersection, so there are only finitely many walks.
For a fixed walk the shifts range over a compact set, and on each
closed face of the probability simplices the norm factors are
continuous. A drop in the support size at the boundary can only
increase the inverse support factor.

The maximizing walk has both sets nonempty. Concatenating any
continuation and cancelling $\exp((ar+cs)/w)$ shows that its
endpoint is a priced maximum. Thus $S\le e^{\xi N}$.

H\"older's inequality gives $1\le |U|^{1-1/h}\|\nu\|_h$,
so $-wm\log\|\nu\|_h\le\omega\log|U|$. Each support factor
is at most one. Consequently
\[
 w\log\Psi_0\le w\log\Psi+ar+cs
 \le w\xi N+\log|Y|+u\log|Z|+ar+cs\le w\xi N+D.
\]
The combined error is at most
$wN(3\xi+4\gamma|\log t_0|)\le\epsilon N$.
This proves the required inequality with a scale independent of $D$.
\end{proof}

We now apply Lemma~\ref{lem:transfer} to $1144$ price records of
Sukhatankar~\cite{Sukh} and Grenfell~\cite{Pool}.
The file \path{tables/base/inputs/offers.json} contains these
records. The \hyperref[pt:records]{source table in
Appendix~\ref*{app:replay}} matches their block numbers to the
original constructions.
\begin{center}
\begin{tabular}{@{}lrrr@{}}
\toprule
Construction & One column & Two columns & Total\\
\midrule
Sukhatankar~\cite{Sukh} & 241 & 337 & 578\\
Grenfell~\cite{Pool} & 527 & 39 & 566\\
\midrule
Total & 768 & 376 & 1144\\
\bottomrule
\end{tabular}
\end{center}
Each record fixes $w,u$. A one-column record specifies a single
quadruple $P=(p,q,a,c)$. A two-column record specifies two
quadruples $P_0,P_1$. We use the \emph{common interpolation}
$P=(1-v)P_0+vP_1$ with the same $v\in[0,1]$ for both thresholds
and both prices.

To apply the earlier results we must also supply two nonnegative
intercepts for the original piecewise linear function $F_S$
of~\cite{Sukh}. Its knots are $0,1$ and $j/400$ for
$4\le j\le396$, with $F_S(0)=F_S(1)=h_*=10100335854/10^{12}$.
We require $F_S(y)\le ay+b_0(1-y)$ and $uF_S(y)\le cy+e_0(1-y)$.
At $y=1$ these inequalities reduce to $a\ge h_*$ and $c\ge uh_*$.
They hold at the endpoints of every record and hence throughout
each interpolation. At the other knots we divide by $1-y$ and
take the maximum of the resulting lower bounds and zero for each
intercept. Linearity gives the two inequalities between knots.
These auxiliary intercepts do not enter the row estimate.

\begin{claim}\label{cl:old}
Every one-column record in the table gives an admissible plan.
Every two-column record gives an admissible plan for each
$v\in[0,1]$.
\end{claim}
\begin{claimproof}
Fix a record and, in the two-column case, fix $v$. Supply the
auxiliary intercepts just constructed. For the $578$ records of
Sukhatankar the pricing result for the original list
in~\cite{Pool} applies to either a single row or a common
interpolation of the two rows of a listed pair. For the $527$
additional one-column records we use the one-column estimate
of~\cite{Pool}. The remaining $39$ pairs belong to the $159$
families for which Grenfell~\cite{Pool} proves the improved
two-column estimate.

In all three cases the row estimate holds for the entire record.
For a pair, the endpoint checks supply the auxiliary intercepts,
while the cited pricing result applies to every common interpolation.
Lemma~\ref{lem:transfer} proves the claim.
\end{claimproof}

\section{A simultaneous bound for unequal orders}\label{sec:descent}

The role of the two affine majorants is to pay for every possible
length of the walk. We state the criterion in a form that allows a
second choice of prices on the diagonal.

Write $N=k+\ell$ and $x=\ell/N$. Let $F$ be a positive, continuous,
piecewise affine function on $[0,1]$, symmetric about $1/2$.
Assume that $1/2$ and $.01$ are knots and that $F$ strictly
majorizes $-x\log x-(1-x)\log(1-x)$ on $[0,.01]$, with
$0\log 0=0$.

For each closed piece $I\subseteq[.01,1/2]$, write
$L_I=F(x)+(1-x)F'_I$, where the slope is that of this piece.
This number is constant on $I$. Choose $z_I=0$ or
$0<z_I<1$ with $(1-z_I)e^{L_I}>1$.
Our requirement is that for every $x\in I$ and $d\in[z_I,1]$
one can use either $(x,d)$ or $(1-x,1-d)$ as $(x',d')$
and find an admissible plan with $p<d'$ and, if $u>0$, $q<1-d'$.
There must also be $b,e\ge0$ such that
\[
 \begin{aligned}
 F(y)&\le ay+b(1-y),\qquad uF(y)\le cy+e(1-y)\qquad(0\le y\le1),\\
 (1-x')(a+e)+x'(b+c)&<(1+w+u)F(x').
 \end{aligned}
\]

\begin{lemma}\label{lem:descent}
Under these requirements there is an absolute constant $C$,
independent of $k,\ell$, such that
\[
 \log(R(k,\ell)-1)\le (k+\ell)F(\ell/(k+\ell))+C\qquad(k,\ell\ge2).
\]
If the requirements at $x=1/2$ hold for all $d\in[0,1]$ with
$F(x')$ in the strict inequality replaced by $B>0$, while both
support inequalities retain $F$, then
$\limsup_{n\to\infty}R(n,n)^{1/n}\le e^{2B}$.
\end{lemma}
\begin{proof}
Put $G(k,\ell)=(k+\ell)F(\ell/(k+\ell))$.
We first prove the uniform bound by contradiction. Suppose that
the excess $\log|W|-G(k,\ell)$ over nonempty avoiding sets is
unbounded.
For each total order take the largest excess
over all pairs of at most that total order. The binomial bound
makes each maximum finite and attainable. Along a sequence of
strictly increasing records choose witnesses with
$T=\log|W|-G(k,\ell)\to\infty$. In particular, $N,|W|\to\infty$.
By symmetry take $x\le1/2$ and pass to a subsequence on which
$x\to x_*$. The bound
$\binom{N}{\ell}\le\exp(N[-x\log x-(1-x)\log(1-x)])$
and continuity give $x_*>.01$.

Take a further subsequence along which the empirical distribution
of $d_R(v,W)$ converges weakly to a probability measure on $[0,1]$.
Fix a point $d$ of its support. Each blue neighborhood in $W$
avoids $(k,\ell-1)$. The record property therefore gives
$d_R(v,W)\ge1-|W|^{-1} -\exp(G(k,\ell-1)-G(k,\ell))$. For real
$t\in[\ell-1,\ell]$ the derivative of $G(k,t)$
away from the breakpoints is $F(y)+(1-y)F'(y)$, where
$y=t/(k+t)$. Since $y$ tends to $x_*$ uniformly on this interval,
integration gives $\liminf (G(k,\ell)-G(k,\ell-1))\ge \min_{I\ni x_*} L_I$. At
$1/2$ only pieces on the left are needed. Choose an incident
piece attaining the minimum. Then $d\ge1-e^{-L_I}$ and $d\ge z_I$.

Choose the plan at $(x_*,d)$, interchanging the two colors and
orders if required. In this orientation again write $k,\ell,x$
for the orders and ratio, and $x'_*$ for the limiting ratio.
By the strict inequalities for the degree thresholds and
$d_B=1-|W|^{-1}-d_R$, all vertices with red degree proportion
in a sufficiently small open neighborhood of the chosen proportion
satisfy the required inequalities with a fixed margin $2t_0$.
In the reversed orientation the limiting distribution is reflected.
The neighborhood has positive limiting measure, so the lower
bound for open sets under weak convergence gives a fixed fraction
$f>0$ eventually. Decrease $t_0$ if necessary so that $q+2t_0\le1$.

We now use the two majorants. By Claim~\ref{cl:walk}, the
record property bounds $\log|Y|$ by $T+G(k-r,\ell)$ and
$\log|Z|$ by $T+G(k,\ell-s)$ whenever both sets are nonempty.
For the first bound use symmetry to evaluate $F$ at
$(k-r)/(k-r+\ell)$, and for the second use $(\ell-s)/(k+\ell-s)$.
The support inequalities give
\[
 \log|Y|\le T+a(k-r)+b\ell,\qquad
 u\log|Z|\le uT+c(\ell-s)+ek.
\]
These estimates also hold at the empty walk. Thus we may use
$D=(1+u)T+(a+e)k+(b+c)\ell$ in the admissibility inequality.
If the gap in the strict inequality at $x'_*$ is $\delta>0$,
then it is at least $\delta/2$ along the subsequence by
continuity, with this same plan and the same supporting lines.
Consequently $wT\le(\epsilon-\delta/2)N-w\log f$, a contradiction for
$\epsilon<\delta/2$. This proves the first
assertion.

For the diagonal assertion, suppose that $\log|W|>2nB$ for
infinitely many $n$ with $W$ avoiding $(n,n)$. Choose a limiting degree
distribution, a support point and a fixed plan as above, this
time using the full degree interval. The first assertion gives
the two walk estimates with $C$ in place of $T$. Substituting
in the admissibility inequality with diagonal gap $\delta>0$ gives
$2n(\delta-\epsilon)<(1+u)C-w\log f$, again impossible for
small $\epsilon$. Now $R(n,n)\le 1+e^{2nB}$ eventually, which
proves the assertion about the limit superior.
\end{proof}

\section{The probability space associated with a failed plan}\label{sec:limit}

To prove admissibility for new pairs of prices, we derive
probabilistic consequences of a failure of the row estimate.
Sections~\ref{sec:rates}--\ref{sec:window} will show that the
proposed prices make these consequences incompatible.

A new family has fixed $w,u>0$, two endpoint quadruples
$(p,q,a,c)$ and two constants $D_1,D_2\in(0,1]$. At each endpoint
we check $a\ge-\log p-w\log D_1$ and $c\ge-u\log q-w\log D_2$.
Convexity of $-\log$ gives the same inequalities at every common
interpolation. In these families $a\ge.1$ and $c\ge u$, so the
auxiliary intercepts for $F_S$ exist by Section~\ref{sec:plans}.
In Sections~\ref{sec:limit}--\ref{sec:window} subscripts $1,2$
refer to columns. In particular, $p_1,p_2$ now denote the minima
of the red and blue thresholds over the family.
For $0<d\le1$ and $0\le t<1$ let $K_d(t)$ be the regular cost
of~\cite{Sukh}, defined in Section~\ref{sec:rates} below, and put
$J_d(t)=(d+(1-d)t)\log(1+t(1-d)/d)+(1-d)(1-t)\log(1-t)$.

Fix a common interpolation for which the plan is inadmissible.
By Lemma~\ref{lem:transfer} the row estimate must fail. We use the
following consequences of the limit argument of
Sukhatankar~\cite[Sections~3 and~49--53]{Sukh}, in the form used
by Grenfell~\cite{Pool}. The \hyperref[pt:law]{limit argument
in Appendix~\ref*{app:replay}} applies also to prices outside
the earlier lists.

First, from failure of the row estimate one obtains a sequence
of priced maxima with limiting densities
$\delta_1\in[p,1]$ and $\delta_2\in[q,1]$. Passing to a joint
limit gives two regular scores, residual scores and a choice of
color. For the two columns the regular costs in this limit are
$K_{\delta_1}$ and $K_{\delta_2}$.

The essential point is the order of the choices. The extraction
gives \emph{one} conditional law on which the spectral description,
the single-column bounds, the mixed tests and the ordered deletion
tests hold together. The strengths used in the tests are rational,
the deletion orders are integers, and the windows form a sequence.
Thus the simultaneous assertions in the extraction involve only
countably many tests. We fix this law for the rest of the argument.
The two price factors are
\[
 D_1^*=\exp(-(a+\log\delta_1)/w),\qquad
 D_2^*=\exp(-(c+u\log\delta_2)/w).
\]
Since $\delta_1\ge p$ and $\delta_2\ge q$, the endpoint bounds
and convexity give $D_i^*\le D_i$.

Let $X_1,X_2$ denote the coupled regular scores. Their marginal
laws are centered and have finite second moments. The
single-column tests give $\E e^{tX_i}\le e^{\mu_i K_{\delta_i}(t)}$ for
every rational $t\in[0,1)$.
If a spectral scale $\theta$ were larger than one, a rational
$t$ strictly between $1/\theta$ and one would give an infinite
moment by the pole in the spectral representation, a contradiction.
Consequently each marginal $X$ has $\gamma\ge0$ and
$0\le\theta_j\le1$ such that
\[
\begin{aligned}
 \operatorname{Var}X&=\gamma+\tfrac12\sum_j\theta_j^2,\\
 \log\E e^{rX}
 &=\tfrac12\gamma r^2+
    \tfrac12\sum_j[-\log(1-r\theta_j)-r\theta_j]\qquad(r<1).
\end{aligned}
\]
In particular, if $K_{\delta_i}(t)\le C_i t^2$ for
$0<t\le.12$, then $\operatorname{Var}X_i\le 2\mu_i C_i$. Indeed, apply Fatou's
lemma to the nonnegative variables
$(e^{tX_i}-1-tX_i)/t^2$ along a rational sequence decreasing
to zero and use centering.

Order the columns by decreasing marginal variance and carry all
parameters along with their column. Either order is allowed in
a tie. To apply the Fourier estimates of~\cite{Sukh} we need
independent variables. Let $X,Y$ be independent with the respective
ordered marginal laws. For $s,t\in[0,1)$ and $\zeta\in\mathbb R$
define
\[
 A=e^{X+tY-\zeta/2},\quad B'=e^{sX+Y+\zeta/2},\qquad
 H(x,y)=\E\min(xA,yB')\qquad(x,y>0).
\]
Use $\widetilde A,\widetilde B$ for the corresponding exponentials
of the coupled pair $X_1,X_2$. The minimum defining $H$
is integrable since it is bounded by the geometric mean and
$(1+s)/2,(1+t)/2<1$. We have $H(x,y)\le\E\min(x\widetilde A,y\widetilde B)$.
Indeed, the conditional scores are associated
\cite[Section~53]{Sukh}. For any two nonnegative, nondecreasing
measurable functions of the respective
coordinates the product expectation under independence is at
most the coupled product expectation. This is symmetric in the
two coordinates. With $u_0=xe^{-\zeta/2}$ and $v_0=ye^{\zeta/2}$,
the pointwise minimum at $(X,Y)$ equals
$\int_0^\infty e^{sX}{\bf1}_{z\le u_0 e^{(1-s)X}}\, e^{tY}{\bf1}_{z\le v_0 e^{(1-t)Y}}\,dz$.
Both factors are nondecreasing in their respective variables.
Applying the product comparison for each $z$ and then Tonelli's
theorem gives the desired inequality.

The conditional law above also supplies a color
$\chi\in\{1,2\}$, residual scores $R_i$ and a sequence of
finite windows of a marked point process. Write
$\pi_i={\bf1}_{\{\chi=i\}}$ and $T_i=X_i+R_i$.
On one window let $\nu$ be its finite intensity measure and
$a_i$ its nonnegative jump functions. In this section and
Section~\ref{sec:window}, $a_i$ denotes a jump, whereas $a,c$
denote pivot prices. Put
\[
 \begin{gathered}
 S(D)=\sum_{\text{points}}D,\qquad
 m(D)=\int D\,d\nu,\qquad c(D)=\int(e^D-1)\,d\nu,\\
 M(D)=c(D)-m(D),\qquad L_D=e^{S(D)-c(D)}.
 \end{gathered}
\]
Sums count positions, including repeated marks. Write
$r_i=R_i-S(a_i)+m(a_i),\; \Delta=|r_1|+|r_2|$. The window construction
of~\cite[Sections~49--53]{Sukh} gives
essentially bounded jumps on each window, with $\Delta\to0$
almost surely as the windows increase. The regular scores and
the color are the same throughout.

We derive the independence needed below from the factorial
moment identity of~\cite[Section~53]{Sukh}. For every bounded
nonnegative measurable function $B_0$ of
$(X_1,X_2,\Delta)$ and every nonnegative integrable mark function
$f$ we have
\[
 \E\left[B_0\sum_{p_1,\ldots,p_k\ {\rm distinct}}
           \prod_{h=1}^k f(y_{p_h})\right]
 =\E[B_0]\left(\int f\,d\nu\right)^k .
\]
Here $k$ is any nonnegative integer, and the sum runs over
ordered tuples of distinct positions $p_h$ with marks $y_{p_h}$.
The marks themselves need not be distinct.
Taking $k=1$ shows that a set of zero intensity contains no points
almost surely. We may therefore replace the two jumps by bounded
versions on each window, simultaneously for the countable sequence.

For disjoint measurable cells $E_j$ with counts $N_j$, put
$f=\sum_j z_j{\bf1}_{E_j}$. Comparing the coefficient of
$\prod_j z_j^{k_j}$ for $k=\sum_j k_j$ and cancelling
$k!/\prod_j k_j!$ gives
\[
 \E[B_0\prod_j(N_j)_{k_j}]=\E[B_0]\prod_j\nu(E_j)^{k_j},
 \qquad (n)_k=n(n-1)\cdots(n-k+1).
\]
We take $(n)_0=1$. The coefficients are integrable by the
identity at $z_j=1$. Summing the binomial expansions gives
$\E[B_0\prod_j(1+v_j)^{N_j}]=\E[B_0]e^{\sum_j v_j\nu(E_j)}$
first for $v_j\ge0$, then for $-1\le v_j\le0$ by absolute
convergence at $v_j=1$. Thus the counts are independent Poisson
variables, independent of the background. The monotone class
theorem extends the assertion to the window counting measure.
In particular, the window is independent of $(X_1,X_2,\Delta)$.
The color $\chi$ may depend on both the scores and the window.

For the following two tests let $t_1=t$ and $t_2=s$ be rational
numbers in $[0,1)$. Put $j=3-i$ and $b_i=a_i+t_i a_j$.
For arbitrary weights $W_i>0$, set $Z_i=W_i e^{X_i+t_i X_j}$.
Choose upper bounds $U_i\ge W_iD_i^* e^{\mu_jK_{\delta_j}(t_i)}$
and $F_i^*\ge W_iD_i^* e^{\mu_jJ_{\delta_j}(t_i)}$.

\begin{lemma}\label{lem:bids}
On every window and for any bounded measurable $C_i\ge b_i$,
\[
 \E[e^{-\Delta}\pi_iZ_iL_{a_i}]\le U_i e^{-M(a_i)},\qquad
 \E[e^{-\Delta}\pi_iZ_iL_{C_i}]\le F_i^* e^{-M(b_i)} .
\]
The choices of $C_i$ may depend on the deterministic window data.
\end{lemma}
\begin{proof}
We use the ordinary mixed test and the ordered deletion tests
of~\cite[Sections~3 and~53]{Sukh} on the law fixed above.
It is crucial that the factor $\pi_i$ be the same in both.
The ordinary mixed test gives
$\E[\pi_i W_i e^{T_i+t_iX_j}]\le U_i$.
Now
$e^{-\Delta}\pi_iZ_i L_{a_i} =\pi_iW_i e^{T_i+t_iX_j}e^{-M(a_i)}e^{-\Delta-r_i}$.
The last factor is at most one. This proves the first estimate.

Put $f=e^{C_i-b_i}-1\ge0$. The ordered deletion inequality,
applied at order $k$ to the product of $k$ copies of $f$, gives
\[
 \E\left[\pi_iW_i e^{T_i+t_i T_j}
       \sum_{p_1,\ldots,p_k\ {\rm distinct}}\prod_{h=1}^k f(y_{p_h})\right]
 \le F_i^*\left(\int e^{b_i}f\,d\nu\right)^k .
\]
The underlying inequality is one of measures, so the choice of
$f$ is made after selecting the law. If necessary replace $C_i$
on the discarded null set by its maximum with the original $b_i$.
Divide by $k!$ and sum from $k=0$. All terms are nonnegative.
The pointwise sum gives $\prod_p(1+f(y_p))=e^{S(C_i-b_i)}$.
The right side becomes $F_i^*e^{c(C_i)-c(b_i)}$. Finally,
\[
 e^{-\Delta}\pi_iZ_i L_{C_i}
 =\pi_iW_i e^{T_i+t_iT_j}e^{S(C_i-b_i)}
           e^{m(b_i)-c(C_i)}e^{-\Delta-r_i-t_i r_j}.
\]
The last factor is at most one, and the two occurrences of
$c(C_i)$ in the resulting exponent cancel. This leaves
$F_i^*e^{-M(b_i)}$, even when $C_i>b_i$.
\end{proof}

\section{The regular cost and the Fourier bounds}\label{sec:rates}

The regular cost controls both the variance of a score and the
price of the ordinary mixed test. We recall the definition of
Sukhatankar~\cite[Sections~3 and~55]{Sukh}.
For a finite system of independent standard normal variables
$Z,W_1,\ldots,W_r$ take a random variable $0\le H_0\le1$ on
the same space. A selection of mass $p$ has
\[
 \E H_0=p,\qquad \E H_0Z=pb,\qquad
 \E[H_0(1-W_j^2)]=p\theta_j,\qquad b,\theta_j\ge0 .
\]
In particular $\theta_j\le1$. With $f(y)=-y-\log(1-y)$,
$K_p(t)$ is the supremum of zero and the values
$P(t)=\tfrac12\left(t^2b^2+\sum_j f(t\theta_j)\right)$ over all such
selections and all finite $r$. To see that the
supremum is finite for $0<p\le1$ and $0\le t<1$, apply Bessel's
inequality to $H_0/p-1$ with the orthonormal variables $Z$ and
$(1-W_j^2)/\sqrt2$. This gives $b^2+\tfrac12\sum_j\theta_j^2\le(1-p)/p$. The
bound $f(t\theta)\le\theta^2 f(t)$ for $0\le\theta\le1$
follows from the power series for $f$ and proves finiteness.

Clearly $K_p(0)=0$. Multiplying a selection of mass $p'\ge p$
by $p/p'$ keeps all its parameters and gives mass $p$.
Thus $K_{p'}(t)\le K_p(t)$. For $0<t<1$ we have
$P(t)/t^2=b^2/2+\tfrac12\sum_j\sum_{m\ge2}\theta_j^m t^{m-2}/m$.
The partial sums are convex and nondecreasing. The limit and
the supremum over selections preserve both properties. Hence
$K_p(t)/t^2$ lies below each of its endpoint chords.

\begin{claim}\label{cl:dilute}
For $0<d<r<1$, put $\gamma=d(1-r)/(r(1-d))$.
If $0\le t<\gamma$, then $K_d(t)\le K_r(t/\gamma)$.
\end{claim}
\begin{claimproof}
For a selection $H_0$ of mass $d$ put
$H_1=1-(1-r)(1-H_0)/(1-d)$. Then $H_1$ is in $[0,1]$ and
has mass $r$. For any centered coordinate $T$ in the conditions
above we have $\E[H_1T]/r=\gamma\E[H_0T]/d$. Thus the parameters
become $\gamma b,\gamma\theta_j$. Their value at $t/\gamma$
equals the original value at $t$. Take the supremum.
\end{claimproof}

We use the bounds on $K$ tabulated by Sukhatankar~\cite{Sukh}
and certified in Grenfell~\cite{Pool}. At density $i/1000$ and
argument $j/100$, a positive entry $v$ gives
$K_{i/1000}(j/100)\le(v/10^8)(j/100)^2$. Consequently $v/10^8$ bounds
$K_p(t)/t^2$ whenever
$p\ge i/1000$ and $0<t\le j/100$. We use the smallest available
such upper bound. We may also interpolate upper bounds on the
normalized cost between two consecutive arguments. When rounding
the density up to $r$ we first replace $t$ by $t/\gamma$
as in Claim~\ref{cl:dilute}, so a bound for the normalized
cost is multiplied by $\gamma^{-2}$. This includes densities
below $.236$. All the arguments after rescaling are checked
against available table entries. For the deletion cost,
with $z=t/(p(1-t))$ we have
$\frac{\partial J_p(t)}{\partial p}=(1-t)(\log(1+z)-z)\le0$. Thus in both
upper bounds of Lemma~\ref{lem:bids} we may
replace $\delta_j$ by the lower density $p_j$ and $D_i^*$ by $D_i$.

Rounding the density down gives a valid upper bound. Near the
diagonal it loses too much precision. We instead interpolate
$pK_p(t)$ at fixed $t$ and bound the error by a multiple of
$(p-a)(b-p)$.

\begin{claim}\label{cl:rotation}
Let $0<a\le p\le b<1$, $\delta=b-a\ge10^{-3}$ and $0\le t<1$.
If $K_a(t)\le C_a$ and $K_b(t)\le C_b$, then
\[
 pK_p(t)\le
 \frac{(b-p)a C_a+(p-a)b C_b}{\delta}
 +\frac{5t^2(p-a)(b-p)}{2a(1-b)(1-t)}
       \sqrt{\frac{2(1-a)}a}.
\]
\end{claim}
\begin{claimproof}
The cases $p=a$, $p=b$ and $t=0$ are immediate. Assume
$a<p<b$ and $t>0$. We first reduce the interpolation error to
a difference of two quantiles and then bound their separation by
a Gaussian rotation.

Fix a selection $H_0$ of mass $p$. Write $x=(c,\theta_1,\ldots,\theta_r)$ for its
parameters, using $c$ for the normal coefficient. The objective
$P(x)$ is convex. Its gradient defines the score
$Y=t^2\left(cZ+\sum_{j=1}^r \frac{\theta_j(1-W_j^2)}{2(1-t\theta_j)}\right)$.
If $x=0$ there is nothing to prove. Otherwise $Y$ has no atoms,
by conditioning on all but one coordinate with nonzero coefficient.
For $s=a,p,b$ choose $q_s$ with $\Pr(Y\ge q_s)=s$, and put
$H_s={\bf1}_{\{Y\ge q_s\}}$ and $L_s=\E[H_sY]$.
The monotonicity of $H_s$ in $Z$ and in each $-W_j^2$ gives
nonnegative selection parameters, by independence. The tangent
plane to $P$ at $x$ therefore gives
$sK_s(t)\ge s\big(P(x)-\nabla P(x)\cdot x\big)+L_s$. Since
$(H_p-H_0)(Y-q_p)\ge0$ and $\E H_p=\E H_0$,
we have $p\nabla P(x)\cdot x=\E[H_0Y]\le L_p$.
Subtracting the interpolated tangent bounds at $a,b$ gives
\[
 pP(x)-\frac{(b-p)aC_a+(p-a)bC_b}{\delta}
 \le\frac{(p-a)(b-p)}{\delta}
 \left(\frac{L_p-L_a}{p-a}-\frac{L_b-L_p}{b-p}\right).
\]
The difference of the two conditional means is at most $q_a-q_b$.

Let $T$ be $Y$ clipped to $[q_b,q_a]$, and let $X,X'$ be
independent standard Gaussian vectors in $\mathbb R^{r+1}$.
Integrate the derivative of $T(X\cos u+X'\sin u)$ over
$0\le u\le\pi/2$. At each $u$ the velocity is a standard
Gaussian vector independent of the position. Its projection on
a unit vector has mean absolute value $\sqrt{2/\pi}$. Thus
\[
 2a(1-b)(q_a-q_b)
 \le \E|T(X)-T(X')|
 \le \sqrt{\pi/2}\,
       \E[{\bf1}_{\{q_b<Y<q_a\}}|\nabla Y|].
\]
The lower bound counts the two orders of the opposite tails.
The clipped function is absolutely continuous along each path,
and the two level sets have Gaussian measure zero.

By the Bessel estimate above,
$c^2+\sum_j\theta_j^2/2\le(1-p)/p$. Since
$|\nabla Y|^2=t^4\left(c^2+ \sum_j\frac{\theta_j^2 W_j^2}{(1-t\theta_j)^2}\right)$,
the triangle inequality in $L^6$ and $\E W_j^{12}=10395$ give
$\big\||\nabla Y|\big\|_{12} \le 10395^{1/12}\frac{t^2}{1-t} \sqrt{2(1-a)/a}$.
The strip has probability $\delta$. H\"older's inequality and
$(11/7)^6\cdot10395\cdot1000<5^{12}$ now give
$\frac{q_a-q_b}{\delta} \le \frac{5t^2}{2a(1-b)(1-t)}\sqrt{\frac{2(1-a)}a}$.
Substitute this estimate and take the supremum over $H_0$.
\end{claimproof}

\phantomsection\label{pt:bands}%
We bound $K_{p_i}(.12)/.12^2$ by $C_i$ and check
$2\mu_i C_i\le4.59$. Monotonicity and the variance bound in Section~\ref{sec:limit}
give the same bound on the variance. In the order of
Section~\ref{sec:limit} the variance of $Y$ determines one of six
closed bands with endpoints $0$, $.055$, $.140$, $.235$, $.285$,
$.340$ and $5$.
For a band $[a,b]$ the required conditions are
$a\le\operatorname{Var}X\le5$, $a\le\operatorname{Var}Y\le b$.
The spectral scales of $X$ are at most one. In the six bands
the respective upper bounds for the scales of $Y$ are
$.332,.530,.686,.755,.825,1$. The square of each of the first
five caps is at least $2b$, and each scale squared is at most
$2\operatorname{Var}Y$ by the spectral formula for the variance.
At a shared endpoint either band suffices.

The Fourier comparison of Sukhatankar~\cite[Sections~57--58]{Sukh}
gives a lower bound for $H(1,1)$ throughout each band. We use the
row numbers of that table, starting at zero. A row
$(b_0,i,j,k,v)$ specifies the band $b_0$ and the parameters
$(s,t,\zeta,V)=(i/50,j/50,k/100,v/10^8)$.
The result gives $H(1,1)\ge V$ for independent marginals
on the entire spectral domain just specified.
For an independent standard normal $Z$, replacing $X$ by
$X+\sigma Z$ adds $\sigma^2$ to $\gamma$ in the spectral formula
and keeps all the scales unchanged. In the range $0\le\sigma\le.63$
we have $4.59+.63^2=4.9869<5$. The lower variance constraint
continues to hold. Conditioning on $Z$ gives
$\E_Z H(e^{\sigma Z},e^{s\sigma Z})\ge V$ for $0\le\sigma\le.63$.
This comparison uses only the two independent marginal laws.
It requires no translation of the conditional color probabilities
appearing in Appendix~\ref{app:translations}.

For the preliminary central prices we use the following six rows,
with the columns ordered by decreasing variance. The full list and
the comparison with the source are described in
\hyperref[pt:records]{Appendix~\ref*{app:replay}}.
\begin{center}\small
\begin{tabular}{@{}crrrrr@{}}
\toprule
$\operatorname{Var}Y$ & Row & $s$ & $t$ & $\zeta$ & $V$\\
\midrule
$[0,.055]$    & 5  & .28 & .06 & $0$    & .87795122\\
$[.055,.140]$ & 22 & .30 & .18 & $0$    & .89225057\\
$[.140,.235]$ & 32 & .28 & .22 & $0$    & .88844070\\
$[.235,.285]$ & 37 & .28 & .28 & $0$    & .89961992\\
$[.285,.340]$ & 47 & .28 & .28 & $0$    & .90049343\\
$[.340,5]$    & 58 & .32 & .34 & $-.03$ & .92898485\\
\bottomrule
\end{tabular}
\end{center}
In particular $s,t<1$ also for the last row, so the geometric
mean bound of Section~\ref{sec:limit} still gives integrability.

\section{Quadratic estimates for the minimum}\label{sec:gauss}

The estimate $H(1,1)\ge V$ concerns a single pair of weights.
The change of measure in Section~\ref{sec:window} will replace
these weights by random variables of mean one. We therefore seek
a lower bound for $H(x,y)$ with a linear part that is unchanged
on averaging and a quadratic error controlled by the variances.
The coefficient of the linear part may depend on the two marginal
laws, but it must work simultaneously for every $x,y>0$.

For the first three tables we have $0<s\le.30$, $0\le t<1$
and $0<V\le.90$. Lemma~\ref{lem:central} gives separate tables
for the six \hyperref[pt:bands]{Fourier rows in Section~\ref*{sec:rates}}, including
two rows outside these ranges. Define
\[
 T(x,y)=(x-1)^2+(y-1)^2-\tfrac74(x-1)(y-1),\qquad
 T_\alpha(x,y)=(x-y)^2+\alpha(x-1)^2 .
\]
Both are nonnegative for $\alpha>0$. We first state precisely
the estimates encoded by the tables. In each table $L_0=0$.
All displayed entries for $100R_i$ are integers.

\begin{lemma}\label{lem:quadratic}
For the four-step and seven-step tables below take $Q=T$.
For the ten-step table take $Q=T_\alpha$. In each case use the
first row satisfying the indicated upper bounds on $s,V$.
There is an index $i$ and a $\lambda\in[L_{i-1},L_i]\cap[0,V]$
such that for every $x,y>0$ $H(x,y)\ge\lambda x+(V-\lambda)y-R_i Q(x,y)$. The
four-step and seven-step tables apply with $V\le.90$.
For the ten-step table the last endpoint is the displayed
upper bound on $V$.
\end{lemma}

\begin{center}\small
\begin{tabular}{@{}r|rrrr|rrrrrrr@{}}
\toprule
 &\multicolumn{4}{c|}{Four steps}&\multicolumn{7}{c}{Seven steps}\\
$s$ at most &\multicolumn{4}{c|}{$100L_i=47,52,61,90$}
 &\multicolumn{7}{c}{$100L_i=34,43,47,51,56,63,90$}\\
\midrule
.24&165&175&185&240&134&144&149&155&163&172&215\\
.26&170&180&195&250&140&153&157&165&170&182&228\\
.28&180&190&205&265&147&161&166&174&181&192&242\\
.30&190&200&220&280&156&171&175&184&191&203&254\\
\bottomrule
\end{tabular}

\medskip
\begin{tabular}{@{}rrr|rrrrrrrrrr@{}}
\toprule
 & & &\multicolumn{10}{c}{$100L_i=20,25,30,35,41,47,53,60,70,100V_{\max}$}\\
$s_{\max}$&$V_{\max}$&$\alpha$&1&2&3&4&5&6&7&8&9&10\\
\midrule
.22&.82&1&72&79&86&94&105&114&124&136&152&173\\
.24&.80&1&75&83&91&99&109&120&131&143&159&178\\
.26&.84&1&82&90&98&109&119&129&140&153&172&197\\
.24&.89&.2&101&101&108&113&120&128&137&148&164&204\\
.26&.89&.2&102&106&114&119&127&135&145&157&173&212\\
.28&.90&.2&108&112&121&127&135&144&155&168&184&223\\
.30&.90&.2&113&118&128&134&143&153&165&179&194&236\\
\bottomrule
\end{tabular}
\end{center}

\begin{proof}[Proof of Lemma~\ref{lem:quadratic}]
A violation for fixed $\lambda$ gives a linear upper bound for $H$.
We first show that violations on opposite sides of $x=y$ cannot
coexist. We then vary $\lambda$ to rule out both.

\phantomsection\label{pt:directions}%
Fix $R=R_i$ and $0\le\lambda\le\min(L_i,V)$.
Put $m_0=V-\lambda$. At $x=y$ the inequality follows from
homogeneity and $H(1,1)\ge V$. At a point of failure with $x>y$
split the integral according as $xA\le yB'$ or $xA>yB'$.
Writing $a,b$ for the two integrals of $A,B'$ on the respective
events gives
\[
 H(X',Y')\le aX'+bY'\quad(X',Y'>0),\qquad H(x,y)=ax+by .
\]
Both coefficients are finite by integrability at the point of
failure. Since $a+b\ge V$, we must have $a<\lambda$.
Indeed, if $a\ge\lambda$, then
$ax+by=a(x-y)+(a+b)y\ge\lambda x+m_0y$.
Write $a=\lambda-u$ with $0<u\le\lambda$. If $k>0$ satisfies
$u(x-y)-ku^2 y\le RQ(x,y)$ everywhere, failure implies $b<m_0+u+ku^2$.
A failure in the other direction $y>x$ similarly gives
$b'=m_0-v$, $0<v\le m_0$, and $a'<\lambda+v+jv^2$
if $v(y-x)-jv^2x\le RQ(x,y)$.

For $T$, both conditions follow by checking $1+k u+4k^2u^2\le(15/4)Rk$ and its
analogue with $j,v$. Indeed the matrix of $T$ in
$x-1,y-1$ has diagonal entries one and off-diagonal entries
$-7/8$. Maximizing the corresponding linear form minus $RT$
gives $4u^2(1+ku+4k^2u^2)/(15R)$ before subtracting $ku^2$.
For $T_\alpha$ set $D=x-y$ and $E=x-1$. The two expressions
are $u(1+ku)D-ku^2E-ku^2$ and $-vD-jv^2E-jv^2$.
Maximizing separately in $D,E$ gives the sufficient conditions
$(1+ku)^2+(ku)^2/\alpha\le4Rk$ and $1+(jv)^2/\alpha\le4Rj$.

\phantomsection\label{pt:exclusion}%
Suppose that both violations occur. Set $w_*=u+v$ and choose $c,h>0$.
Put
\[
 \tau=hw_*,\quad \sigma=\tau/(1-s),\quad
 \eta=(1-s^2)\sigma^2/2,\quad f=s^2\sigma^2/2,
 \quad p=\Phi(-c),\quad D=\Phi(c)-\Phi(c-\tau),
\]
where $\Phi,\phi$ denote the standard normal distribution function
and density. Choose $\sigma\le.63$. Integration of
$\phi(c-r)=\phi(c)e^{cr-r^2/2}$ gives $D\ge\phi(c)\tau(1+c\tau/2-\tau^2/6)$.
If both violations occur, we may choose the smaller of two
linear upper bounds at each realization of the independent normal
$Z$ in \hyperref[pt:bands]{Section~\ref*{sec:rates}}. We use the first bound above a
cut in $Z$ and the second below it. For any $q,z$,
$\E[e^{qZ}{\bf1}_{Z\ge z}]=e^{q^2/2}\Phi(q-z)$
by completing the square.

If $u\ge v$, cut at $c+s\sigma$ and divide the Gaussian
comparison of \hyperref[pt:bands]{Section~\ref*{sec:rates}}
by $e^{\sigma^2/2}$. This gives
\[
 Ve^{-f-\eta}\le(p+D)a+(1-p-D)a'+e^{-\eta}(pb+(1-p)b').
\]
Put $L=\lambda-pu+(1-p)v\ge0$. Substituting the bounds on
$a,b,a',b'$ and moving $Dw_*$ to the left gives on the right
at most $(1-e^{-\eta})L+Ve^{-\eta}(1-e^{-f})+ pku^2+(1-p)jv^2$. Hence
\[
 Dw_*\le Vf+\eta[\lambda-pu+(1-p)v]+pku^2+(1-p)jv^2 .
\]
If $v\ge u$, cut at $-c+\sigma$ and divide by $e^f$. Now
\[
 Ve^{-f}\le e^\eta((1-p)a+pa')+(1-p-D)b+(p+D)b'.
\]
Use $1-e^{-f}\le f$ and
$e^\eta-1\le\eta/(1-\eta/2)$, the latter following term by
term from $n!\ge2^{n-1}$ for $n\ge1$. Since $0\le\eta<1$
and $\lambda\ge u$, we get
\[
 Dw_*\le Vf+
 \frac{\eta[\lambda-(1-p)u+p(v+jv^2)]}{1-\eta/2}
                +(1-p)ku^2+p jv^2 .
\]

\phantomsection\label{pt:cells}%
To cover all $u,v>0$, including pairs arbitrarily close to zero,
we work with their ratio and maximum. Write $\bar V,\bar s$ for
the upper bounds in the selected table row. Divide the ranges of
$\min(u,v)/\max(u,v)$ and $\max(u,v)$ into twelve equal parts
each, on $[0,1]$ and $[0,\bar V]$, respectively. In one such
rectangle write these two ranges as $[x,y]$ and $[a,b]$.
Let $u_0,v_0$ be the lower bounds $a,xa$ in the first case and
$xa,a$ in the second, and let $u_1,v_1$ be the corresponding
upper bounds using $b,yb$. Discard a rectangle if $u_0>L_i$
or $u_0+v_0>\bar V$. Use
\[
 \lambda\le l=\min(L_i,\bar V-v_0),\quad
 w_0=(1+x)a,\qquad w_1=\min(\bar V,(1+y)b).
\]
For $k,j$ check the two curvature inequalities for $T$ or $T_\alpha$ at
upper bounds for $u,v$. They can be decreased to
$\min(u_1,l)$ and $\min(v_1,\bar V-u_0)$, respectively.
In the four-step table the original $u_1,v_1$ suffice.
All left sides are nondecreasing in $u,v$.

Let $p_-\le p\le p_+$ and $\phi_-\le\phi(c)$ be the rational
bounds described in Appendix~\ref{app:replay}. In the first case set
\[
 Y_0=(1-p_-)y-p_-,\qquad
 E=\max(0,l+\max(aY_0,bY_0)),\qquad
 C=\max_{r\in\{x,y\}}\frac{p_+ k+(1-p_-)jr^2}{(1+r)^2}.
\]
In the second case set
\[
\begin{aligned}
 Y_0&=p_+-(1-p_+)x,\qquad
 E=\max(0,l+\max(aY_0,bY_0)+p_+jb^2),\\
 C&=\max_{r\in\{x,y\}}\frac{p_+ j+(1-p_-)kr^2}{(1+r)^2}.
\end{aligned}
\]
Then $E$ bounds the bracket in the corresponding inequality,
and $C$ bounds its last two terms divided by $w_*^2$. Indeed,
the derivative of $(a_0+b_0r^2)/(1+r)^2$ has the sign of
$b_0r-a_0$, so the maximum occurs at an endpoint.

The check finds positive $c,h$ with $hw_1\le.63(1-\bar s)$ and
$\eta_1=\frac{h^2w_1^2(1+\bar s)}{2(1-\bar s)}<1$. With $d_0=1$ in the first
case and $d_0=1-\eta_1/2$ in the second,
the required strict comparison is
\[
 \phi_-h(1+ch w_0/2-h^2w_1^2/6)>
 C+h^2\left(\frac{\bar V\bar s^2}{2(1-\bar s)^2}
             +\frac{(1+\bar s)E}{2(1-\bar s)d_0}\right).
\]
The lower estimate for $D$ shows that the left side is at most $D/w_*$.
The right side is an upper bound for the estimate of $Dw_*$
in the corresponding case above, divided by $w_*^2$.
Thus the two failures cannot occur together. The four-step,
seven-step and ten-step checks cover $3272$, $5476$ and $12889$
rectangles, respectively. \hyperref[pt:rounding]{Appendix~\ref*{app:replay}} gives the
rational enclosures used in these comparisons.

\phantomsection\label{pt:junction}%
For fixed $R_i$, failure in each direction is relatively open in
$\lambda$, being a union of strict inequalities. The two open sets
are disjoint on the interval under consideration. Failure at $x>y$
is impossible at $\lambda=0$ since it requires $u>0$ with
$u\le\lambda$. Thus if the first interval has no successful
coefficient, it lies entirely in the failure set for $y>x$.
At a junction, increasing $R_i$ cannot introduce failure at $x>y$
since $Q\ge0$. If no coefficient succeeds on the next interval,
connectedness therefore forces failure at $y>x$ throughout that
interval as well. Continue to the interval containing $V$. At
$\lambda=V$ failure at $y>x$ would require $0<v\le V-\lambda$.
This contradiction proves the lemma.
\end{proof}

The contribution of the variance in the first column will be proportional
to $(1+\alpha)R_i$. We can reduce $\alpha$ on four of the six
rows by choosing the intervals for $\lambda$ separately and
subdividing the rectangles that need a sharper estimate.

\begin{lemma}\label{lem:central}
For each of the six rows in \hyperref[pt:bands]{Section~\ref*{sec:rates}}, there are
a step $i$ of the corresponding table below and a coefficient
$\lambda\in[L_{i-1},L_i]\cap[0,V]$ such that
$H(x,y)\ge\lambda x+(V-\lambda)y-R_iT_\alpha(x,y)$
for all $x,y>0$.
Here $L_0=0$. Each pair in the last column gives
$(1000L_i,100R_i)$, in order from left to right and then from
top to bottom within a row group.
\end{lemma}

\begin{center}\small
\setlength{\tabcolsep}{4pt}
\begin{tabular}{@{}lrrcl@{}}
\toprule
Rows & $\bar s$ & $\bar V$ & $\alpha$ & $(1000L_i,100R_i)$\\
\midrule
5, 22 & .30 & .901 & $1/5$ & $(901,240)$\\
\addlinespace
32 & .28 & .889 & $3/25$ & $(420,133),(440,136),(450,137),(460,139)$\\
&&&& $(470,140),(480,142),(490,143),(500,145)$\\
&&&& $(510,146),(530,150),(550,153),(600,161)$\\
&&&& $(700,178),(889,215)$\\
\addlinespace
37, 47 & .28 & .901 & $3/25$ & $(420,134),(440,137),(450,138),(460,140)$\\
&&&& $(470,141),(480,143),(490,144),(500,146)$\\
&&&& $(510,147),(530,150),(550,154),(600,162)$\\
&&&& $(700,179),(901,218)$\\
\addlinespace
58 & .32 & .930 & $3/25$ & $(530,173),(550,176),(570,180),(590,183)$\\
&&&& $(620,189),(650,195),(740,212),(930,249)$\\
\bottomrule
\end{tabular}
\end{center}

\begin{proof}
Apply the two \hyperref[pt:directions]{curvature inequalities}
for $T_\alpha$ at the indicated value of $\alpha$. In the
\hyperref[pt:exclusion]{Gaussian comparison} and the
\hyperref[pt:cells]{rectangle test}, use $s\le\bar s<1$ and
$V\le\bar V$ from the same row and require
$h w_1\le .63(1-\bar s)$ so that $\sigma\le.63$.

For rows 5 and 22 divide each axis into twelve equal parts as
before. For the other rows start with six equal parts.
In both orders of $u,v$,
discard a rectangle only when $u_0>L_i$ or
$u_0+v_0>\bar V$. If a rectangle has yet to pass the strict
comparison, bisect both sides and
check all four children. The children cover the entire parent,
including the boundary. The largest subdivision parameter is
$6\cdot2^8=1536$. This leaves $3373$ rectangles, counting
each common table once.
The minimum difference between the two sides of the strict
comparison is $\frac{51061462036546519}{166464000000000000000000}>0$. Thus the
two directions of failure cannot occur together.
In each table $\alpha$ is fixed, $R_i$ is nondecreasing, and the
last $L_i$ is at least $V$. The \hyperref[pt:junction]{connectedness
argument} in the proof of Lemma~\ref{lem:quadratic} gives the
desired coefficient.
\end{proof}

We can refine these tables because a step contributes its lower
endpoint $L_{i-1}$ to the linear estimate below and its upper
endpoint $L_i$ to the curvature check. Narrowing
this interval lets us use a smaller penalty on its left part and
a larger lower endpoint on its right part. For the preliminary central
calculation insert the following pairs \emph{in increasing order}
of $L_i$. Both coordinates here are in thousandths.
\begin{center}\small
\begin{tabular}{@{}rl@{}}
\toprule
Rows & Additional $(1000L_i,1000R_i)$\\
\midrule
32 & $(400,1300),(410,1315),(415,1323),(425,1338)$\\
   & $(430,1345),(435,1353),(445,1365)$\\
37, 47 & $(455,1390),(465,1405),(475,1420),(485,1435),(495,1450)$\\
\bottomrule
\end{tabular}
\end{center}
For an inserted pair the proof above applies up to its new
upper endpoint. There are $987$ additional rectangles, with
the same maximum subdivision
parameter and a minimum difference greater than $2\cdot10^{-6}$.
The old comparisons still hold on the shortened intervals.
Within each table $\alpha$ is unchanged and the enlarged list of
$R_i$ is nondecreasing. The argument at the junctions therefore
proves Lemma~\ref{lem:central} for the refined tables as well.

For four rows with $t=0$ we need the bound only on the line
$x=1$. We can then use two Fourier comparisons for the same
function. The second column identifies another row
of the Fourier table of \hyperref[pt:bands]{Section~\ref*{sec:rates}}.
\begin{center}
\begin{tabular}{@{}rrll@{}}
\toprule
Row&Auxiliary row&$100L_i$&$100R_i$\\
\midrule
1&7&19,23&57,57\\
8&9&19,21,23,26&58,58,62,68\\
11&7&19,21,25,29,40&65,68,75,82,92\\
13&2&19,21,23,26,30,35,45&76,79,83,89,97,106,126\\
\bottomrule
\end{tabular}
\end{center}
\begin{lemma}\label{lem:paired}
For each of these rows there exist $i$ and
$\lambda\in[L_{i-1},L_i]$ such that for all $y>0$, $H(1,y)\ge\lambda+(V-\lambda)y-R_i(y-1)^2$.
\end{lemma}
\begin{proof}
Each auxiliary row has the same band and $s,t$, with a larger
shift $\zeta'$. Denote its bound by $V'$. Put
$D_*=e^{\zeta'-\zeta}-1$ and $A_*=e^{(\zeta'-\zeta)/2}V'-V$.
Multiplying its two exponentials by $e^{(\zeta'-\zeta)/2}$
gives $H(1,1+D_*)\ge V+A_*$. In all four cases $A_*>0$,
as follows by the exponential bounds in \hyperref[pt:rounding]{Appendix~\ref*{app:replay}}.

In the curvature inequalities for $T_\alpha$ set $1/\alpha=0$, since $E=x-1=0$ in
the completion of squares. We may take $j=1/(4R_i)$. A failure
at $y>1$ gives $b'=V-\lambda-v$ and $a'<\lambda+v+jv^2$.
The linear upper bound $a'+b'(1+D_*)$ therefore implies
$A_*<D_*(V-\lambda-v)+jv^2$. Use a positive lower bound $A_-$ for $A_*$ and an
upper
bound $D_+$ for $D_*$ in this inequality, since $b'\ge0$.
In the \hyperref[pt:cells]{rectangle test} use the actual
$V,s$. Decrease $l$ further to the minimum of its old value and
\[
 V+\max_{r\in\{v_0,\min(v_1,V-u_0)\}}
                  \left(-r+(jr^2-A_-)/D_+\right).
\]
The maximum is at an endpoint by convexity. Discard a cell with
$u_0>l$, and use $u\le\min(u_1,l)$ for $k$. Although the putative
violations lie on $x=1$, the two linear upper bounds hold for
all $x,y>0$. We may therefore use both in the Gaussian integral.
The strict rectangle comparison holds on the
remaining $2698$ cells. At the final endpoint $L$ the four rows
satisfy $\max\{D_+(V-L),j(V-L)^2\}\le A_-$.
By convexity in $v$ this rules out the necessary inequality for $A_*$ for
$\lambda=L$ and all $0\le v\le V-L$. The preceding connectedness
argument now ends at $L$.
\end{proof}

For the same four main rows we can strengthen the preceding
argument. Here $t=0$, $\E X=0$ and $\operatorname{Var}Y\le.055$.
For $\tau>0$ the spectral formula for $Y$ gives
$\log\E e^{-\tau Y}\le \tfrac12\tau^2\operatorname{Var}Y \le .055\tau^2/2$,
since $q-\log(1+q)\le q^2/2$ for $q\ge0$.
For $r,\beta>0$ put
\[
 \gamma=1-\zeta/2-\log\beta,\qquad
 h=1+\zeta/2+\log(rs/\beta)-s\gamma .
\]
Using $e^a\ge b(1+a-\log b)$ with $b=\beta$ and $b=\beta/s$,
respectively, gives
\begin{align*}
 e^{X-\zeta/2}&\ge \beta X+\beta\gamma,\\
 r e^{sX+Y+\zeta/2}&\ge \beta X+\beta\gamma+(\beta/s)(Y+h).
\end{align*}
The two lower bounds have the same slope in $X$. Taking the minimum,
then expectations, and using $a_+\le e^{\tau a-1}/\tau$, we obtain
$H(1,r)\ge\beta\gamma-\frac{\beta}{s\tau} \exp(.055\tau^2/2-\tau h-1)$. For
each triple below take a lower bound $A_r$ for the right
side minus $V$, keeping only positive values.
\begin{center}\small
\begin{tabular}{@{}rcc@{\qquad\qquad}rcc@{}}
\toprule
$r$&$\beta$&$\tau$&$r$&$\beta$&$\tau$\\
\midrule
2.0&.540&7.56&3.0&.805&9.02\\
2.2&.595&7.86&3.3&.875&9.50\\
2.4&.650&8.14&3.6&.940&10.00\\
2.6&.705&8.40&4.0&1.020&10.67\\
2.8&.755&8.73&5.0&1.145&12.84\\
\bottomrule
\end{tabular}
\end{center}

\begin{lemma}\label{lem:newlines}
The conclusion of Lemma~\ref{lem:paired} also holds with the
following table.
\begin{center}\small
\begin{tabular}{@{}rrll@{}}
\toprule
Row&Auxiliary row&$100L_i$&$100R_i$\\
\midrule
1&7&20,21,23&51,52,54\\
8&9&19,20,21,22,23,24,25,26&54,55,56,58,60,62,64,66\\
11&7&19,21,25,29,40&65,68,75,82,92\\
13&2&19,21,23,26,30,35,45&71,75,78,84,94,103,123\\
\bottomrule
\end{tabular}
\end{center}
\end{lemma}
\begin{proof}
At a failure with $y>1$ the same linear upper bound used in
Lemma~\ref{lem:paired} satisfies, for every retained $r$,
$V+A_r\le a'+rb'<V+jv^2+(r-1)(V-\lambda-v)$. Thus
$\lambda<V-v+(jv^2-A_r)/(r-1)$. On each cell reduce the
previous upper bound for $\lambda$ by taking its minimum with
the maximum of this expression over the two endpoints
$v_0,\min(v_1,V-u_0)$, separately for each $r$. This is valid
by convexity. Split each of the two coordinate ranges into
$24$ equal parts. The same curvature and Gaussian comparisons
as in Lemma~\ref{lem:paired} hold on all $12947$ remaining
cells. The original auxiliary row excludes failure at $y>1$
at the last endpoint with the
new $R_i$. The connectedness argument therefore applies.
\end{proof}

For rows 8 and 13 we also use the following alternatives to the
corresponding rows of Lemma~\ref{lem:newlines}. Each list gives a
complete table for that row, starting at $L_0=0$.
\begin{center}\small
\begin{tabular}{@{}rrll@{}}
\toprule
Row & Auxiliary row & $1000L_i$ & $1000R_i$\\
\midrule
8 & 9 & 201,210,220,230,240,250,260 & 528,543,558,577,592,610,626\\
13 & 2 & 190,210,230,260,300,350,450 & 690,720,755,810,885,974,1090\\
\bottomrule
\end{tabular}
\end{center}
Keep the bounds on $\lambda$ from the auxiliary row and the two
parallel tangents. In both orders start with six equal divisions
on each axis. Discard a rectangle if $u_0>L_i$, $u_0+v_0>V$
or $u_0>l$, with $l$ now the minimum of all the upper bounds.
Otherwise check the \hyperref[pt:cells]{strict rectangle inequality}.
If the comparison is inconclusive, bisect each side and use all
four children, including their boundaries. This leaves $859$
rectangles, with subdivision parameter at most $96$ and gap
at least $126457/10^{12}$. At the last endpoint $L$ in each row
we also have $\max\{D_+(V-L),(V-L)^2/(4R_i)\}\le A_-$. This excludes the second failure at $L$ as in
Lemma~\ref{lem:paired}. Since the penalties are nondecreasing,
the same connectedness argument proves the asserted alternatives.

\section{Combining the two tests on a window}\label{sec:window}

We now compare the upper bounds of Lemma~\ref{lem:bids} with the
lower bounds of Section~\ref{sec:gauss}. The difficulty is that
the two columns generally use different changes of measure.
We first express both relative to a single probability measure.
This leaves a variance cost in each column. We then show how the
discounts in Lemma~\ref{lem:bids} offset these costs.

Let $g_1,g_2>0$ and take $W_1=g_1e^{-\zeta/2}$,
$W_2=g_2e^{\zeta/2}$. Thus $Z_1=g_1\widetilde A$ and
$Z_2=g_2\widetilde B$. For the whole sequence of windows fix
upper bounds
\[
 U_i\ge W_iD_i e^{\mu_j K_{p_j}(t_i)},\qquad
 F_i^*\ge\max\{U_i,W_iD_i e^{\mu_j J_{p_j}(t_i)}\},
 \qquad j=3-i.
\]
Here $p_j$ is the lower density for the entire price family.
These choices satisfy the two price bounds of Lemma~\ref{lem:bids}.

For each column choose $0<d_i\le l_i\le1$.
The first parameter mixes two tests and the second determines
the common change of measure. Define
\[
 e^G=\max_i\{(1-l_i)e^{a_i}+l_i e^{b_i}\},\quad
 e^{C_i}=e^G+k_i(e^G-e^{a_i}),\quad k_i=(1-l_i)/l_i .
\]
Here $G$ is a function of the mark. The maximum ensures that
$e^G$ dominates both proposed mixtures of intensities. In
particular $a_i\le G\le a_1+a_2$ and
$e^{C_i}=(e^G-(1-l_i)e^{a_i})/l_i\ge e^{b_i}$, as required
in Lemma~\ref{lem:bids}.
The tilts are bounded on each fixed window. Put
$P_i=(1-d_i)L_{a_i}+d_i L_{C_i},\quad Q_i=P_i/L_G$. For any bounded measurable
$D$, independence of Poisson
counts gives $\E e^{S(D)}=e^{c(D)}$ first for simple functions,
then by uniform approximation, using the exponential moments of
the total number of points. Thus $\E L_D=1$. Write $\E_G$ for
expectation under the density $L_G$. In particular $\E_G Q_i=1$.

\begin{lemma}\label{lem:compare}
Along the sequence of windows we have, uniformly in the
choices of $d_i,l_i$ allowed above,
\[
 \E_G H(g_1 Q_1,g_2 Q_2)
 \le S_*+o(1),\qquad
 S_*=\sum_{i=1}^2
 \big[(1-d_i)U_i e^{-M(a_i)}+d_i F_i^* e^{-M(b_i)}\big].
\]
\end{lemma}
\begin{proof}
Since both tests use the same color,
$\min(P_1Z_1,P_2Z_2)\le\pi_1P_1Z_1+\pi_2P_2Z_2$ pointwise.
Multiply by $e^{-\Delta}$, take expectations, and apply
Lemma~\ref{lem:bids} to each term. We obtain
$\E[e^{-\Delta}\min(P_1Z_1,P_2Z_2)]\le S_*$. First set $d_i=l_i=1$ for both
columns. Then $P_i=L_G$,
with $G=\max(b_1,b_2)$. Independence of the window and background
gives $\E[e^{-\Delta}\min(Z_1,Z_2)]\le F_1^*+F_2^*$.
Fatou's lemma gives integrability of $\min(Z_1,Z_2)$.

Return to arbitrary allowed parameters. Conditional on
$(X_1,X_2,\Delta)$, each $P_i$ has mean one. By concavity of the
minimum, removing the factor $e^{-\Delta}$ increases the left
side by at most $\E[(1-e^{-\Delta})\min(Z_1,Z_2)]\longrightarrow0$ by
dominated convergence, independently of these parameters.
Changing measure by $L_G$ leaves the background law unchanged
and independent of the window. Apply the association inequality from Section~\ref{sec:limit}
conditional on the window and use homogeneity to get
\[
 \E_G H(g_1Q_1,g_2Q_2)\le
 \E_G\min(Q_1 Z_1,Q_2 Z_2)=\E\min(P_1Z_1,P_2Z_2).
\]
The comparison follows.
\end{proof}

To bound the variance, set
$h_i=1-e^{a_i-G}$ and $z_i=\tfrac12\int e^G h_i^2\,d\nu$. For bounded $D,E$, using
the Poisson exponential identity on $D+E-G$ gives
$\E_G\frac{L_D L_E}{L_G^2} =\exp\int e^G(e^{D-G}-1)(e^{E-G}-1)\,d\nu$. For
column $i$ the relative intensity changes in the two terms
are $-h_i$ and $k_i h_i$. Consequently
\begin{align*}
 \operatorname{Var}_G Q_i&=v(d_i,l_i,z_i),\\
 v(d,l,z)&=(1-d)^2e^{2z}+2d(1-d)e^{-2kz}
                  +d^2 e^{2k^2z}-1,\qquad k=(1-l)/l.
\end{align*}
Expanding the four terms of $\E_G Q_1Q_2$ and bounding each
exponential from below by one plus its exponent gives
\[
 \operatorname{Cov}_G(Q_1,Q_2)\ge
 (1-d_1/l_1)(1-d_2/l_2)\int e^G h_1h_2\,d\nu\ge0.
\]
Here $-(1-d_i)+d_i k_i=d_i/l_i-1$. This is the step that allows
us to use a smaller mixing fraction than the one defining $G$.

\begin{claim}\label{cl:mass}
We have $z_1+z_2\le M(G)\le \sum_i [(1-l_i)M(a_i)+l_i M(b_i)]\le\sum_i M(b_i)$.
\end{claim}
\begin{claimproof}
For the first inequality work pointwise with $G$ fixed and
decrease $a_2$ to $G-a_1$. This can only increase the left
side. Put $q=e^{a_1}+e^{G-a_1}$. The sum of the two integrands
is now $e^G-q+q^2/(2e^G)-1$. Since
$2e^{G/2}\le q\le1+e^G$, convexity reduces the upper bound
$e^G-1-G$ to the two inequalities
$G\le2(e^{G/2}-1)$ and $2G\le e^G-e^{-G}$.
Both follow by differentiation for $G\ge0$.
For the next inequality use convexity of $y-1-\log y$
on $[1,\infty)$ on the maximizing column in the definition of $G$
and add the nonnegative contribution of the other column.
The last inequality follows from $a_i\le b_i$.
\end{claimproof}

\phantomsection\label{pt:three}%
Fix a step and a coefficient $\lambda$ supplied by the applicable
one of Lemmas~\ref{lem:quadratic}, \ref{lem:central},
\ref{lem:paired} and~\ref{lem:newlines}. Write $L$ for the lower
endpoint of this step and $R$ for its quadratic coefficient.
From now on $i,j$ index the columns. Combining the quadratic
lower bound with Lemma~\ref{lem:compare} and dropping the
nonpositive covariance term shows that failure requires
$P_0\le S_*+R'_1 v(d_1,l_1,z_1)+R'_2 v(d_2,l_2,z_2)+o(1)$.

For the four-step and seven-step tables take $(g_1,g_2)=(g,1)$,
$g\ge1$. The linear term in Lemma~\ref{lem:quadratic} has mean
$V+(g-1)\lambda\ge V+(g-1)L$.
Expanding $\E_G T(gQ_1,Q_2)$ gives
$(g-1)^2+g^2\operatorname{Var}_G Q_1+\operatorname{Var}_G Q_2$
minus $(7/4)g\operatorname{Cov}_G(Q_1,Q_2)$. By
Lemma~\ref{lem:compare}, the required bound holds with
\[
 P_0=V+(g-1)L-R(g-1)^2,\quad R'_1=Rg^2,\quad R'_2=R .
\]

For the ten-step table and the tables of Lemma~\ref{lem:central}
take $(g_1,g_2)=(1,g)$, $0<g\le1$.
Now the linear term has mean $gV+(1-g)\lambda$.
Expanding $T_\alpha$ and using $\E_G Q_i=1$ gives
\[
 \E_G T_\alpha(Q_1,gQ_2)=(1-g)^2+(1+\alpha)\operatorname{Var}_G Q_1
 +g^2\operatorname{Var}_G Q_2-2g\operatorname{Cov}_G(Q_1,Q_2).
\]
We may therefore take
\[
 P_0=gV+(1-g)L-R(1-g)^2,\quad
 R'_1=R(1+\alpha),\quad R'_2=Rg^2.
\]
For the paired rows of Lemmas~\ref{lem:paired} and~\ref{lem:newlines},
keep these $g_i$ and $P_0$ but set $d_1=l_1=1$. Then $Q_1=1$, and
the corresponding lemma gives the same bound with $R'_1=0$,
$R'_2=Rg^2$. Since $t=0$, $J_{p_2}(0)=K_{p_2}(0)=0$ and
we can take $F_1^*=U_1$ for the small-mass comparison below.

\phantomsection\label{pt:saving}%
To contradict this inequality, choose a threshold $0\le m\le1$
for each step and compare it with the total mass $\sum_i M(b_i)$.

If $\sum_i M(b_i)\ge m$, take $d_i=l_i=1$.
Then $Q_1=Q_2=1$. Since $M(b_i)\ge0$, decreasing their sum
to $m$ can only increase the upper bound for $S_*$.
Convexity on that segment gives
$S_*\le \max(F_1^*,F_2^*)+e^{-m}\min(F_1^*,F_2^*)<P_0$, where the strict
inequality is verified for the chosen step.
Thus the \hyperref[pt:three]{necessary inequality for failure} cannot
hold along a sequence of such windows. If $m=0$ this settles
the step.

It remains to consider $\sum_i M(b_i)<m$. In this case
$z_1+z_2<m$ by Claim~\ref{cl:mass}. For $0\le x\le m$ we have
$1-e^{-x}\ge c_m x$ with either $c_m=1-m/2$ or
$c_m=1-m/2+m^2/6-m^3/24$.
Indeed $(1-e^{-x})/x=\int_0^1 e^{-tx}\,dt$ for $x>0$,
and the Taylor polynomials of degrees one and three give
lower bounds for $e^{-tm}$. We use the second value for the
ten-step and paired tables.
Put $A_i'=M(a_i)$ and $B_i'=M(b_i)$.
The saving in column $i$ from replacing its undiscounted price
$(1-d_i)U_i+d_i F_i^*$ by its contribution to $S_*$ is at least
\[
 c_m[(1-d_i)U_i A_i'+d_iF_i^*B_i']
 \ge c_m[U_i A_i'+d_iF_i^*(B_i'-A_i')].
\]
Choose $0\le\rho\le c_m\min_i\{U_i,(d_i/l_i)F_i^*\}$.
Summing over the two columns and applying Claim~\ref{cl:mass}
gives a saving of at least
$\rho\sum_i[A_i'+l_i(B_i'-A_i')]\ge\rho(z_1+z_2)$.

For the paired rows we only need a saving of $\rho z_2$.
Write $d=d_2,l=l_2$. We can use
$\rho=c_m\min\{U_2,dF_2^*/l,2U_1,U_1+dF_2^*s^2\}$. To prove this, fix a mark,
put $A=a_2,B=a_1$,
$\psi(x)=e^x-1-x$ and $Z=\frac12e^G(1-e^{A-G})^2$.
After division by $c_m$, a lower bound on the saving is
the integral of $U_1\psi(B)+(1-d)U_2\psi(A)+dF_2^*\psi(A+sB)$. If
$e^G=(1-l)e^A+l e^{A+sB}$, the pointwise proof of
Claim~\ref{cl:mass} gives $Z\le(1-l)\psi(A)+l\psi(A+sB)$.
The last two terms of the integrand dominate
$\min\{U_2,dF_2^*/l\}Z$ by the same subtraction as above.
Otherwise $G=B$ and $Z\le\cosh B-1\le\psi(B),\; 2Z\le\psi(B)+B^2/2$. For the
second inequality use $e^{-B}\le1-B+B^2/2$.
Also $\psi(A+sB)\ge s^2B^2/2$. Put $q=\min(U_1,dF_2^*s^2)$.
The first and last terms together are at least
$(U_1-q)Z+2qZ$. This gives the stated value of $\rho$.

On short intervals we can sharpen this saving for the rows of
Lemma~\ref{lem:newlines}. Set
\[
 (p_1,p_2,p_3)=(U_1,(1-d)U_2,dF_2^*),\qquad
 (x_1,x_2,x_3)=(M(B),M(A),M(A+sB)).
\]
These $p_i$ are coefficients local to this paragraph.
Before multiplication by $c_m$, the preceding pointwise proof
gives $\sum_i p_ix_i\ge r_*z_2$ for any
$0\le r_*\le\min\{U_2,dF_2^*/l,2U_1,U_1+dF_2^*s^2\}$. If
$0<\omega\le\min_i p_i$, concavity of $1-e^{-x}$ implies
$p_i(1-e^{-x_i})\ge\omega(1-e^{-p_ix_i/\omega})$.
Since $(1-e^{-a})(1-e^{-b})\ge0$ for $a,b\ge0$, summing gives
\[
 \sum_i p_i(1-e^{-x_i})
 \ge\omega(1-e^{-r_*z_2/\omega})
 \ge r_*z_2-r_*^2z_2^2/(2\omega).
\]
Thus on an interval ending at $z_+$ we may use the saving
$\rho z_2$ with $\rho=\max\{c_mr_*,\,r_*-r_*^2z_+/(2\omega)\}$. We fix lower
bounds for $r_*$ and $\omega$ before applying this
argument. If no positive $\omega$ is available, use $c_mr_*$
alone. The coefficient is constant on each interval.

Near the diagonal we estimate the two discounts together. The
following comparison applies whenever the lower estimate for the
expected minimum has the form used in the \hyperref[pt:three]{necessary inequality for failure}.
Write $A_i'=M(a_i)$ and $B_i'=M(b_i)$. Assume $B_1'+B_2'<m<1$.

\begin{claim}\label{cl:truncate}
Suppose $0\le t_i\le 1/2$, $0<d_i\le l_i\le1$ and
$d_iF_i^*t_i^2\le U_j$ for $j=3-i$, in both columns. Put
\[
 e_i=d_i(F_i^*-U_i),\quad q_i=(1-m)d_iF_i^*t_i^2,\quad
 U_i\le H_i^0\le U_i+e_i,\quad H_i=H_j^0+q_i .
\]
For each mark define
\[
 \begin{aligned}
 x_i&=t_i a_j, & I_i&=e^{\min(a_i,x_i)}(e^{x_i}-1),\\
 e^G&=\max_i\{e^{a_i}+l_i I_i\},&
 e^{C_i}&=e^{a_i}+(e^G-e^{a_i})/l_i .
 \end{aligned}
\]
With $z_i$ computed using this $G$ and $v_i=v(d_i,l_i,z_i)$,
we have
\[
 P_0\le U_1+U_2+
 \sum_{i=1}^2\big[(F_i^*-U_i)d_i+R_i'v_i-H_i(z_i-z_i^2/2)\big]+o(1).
\]
We also have $\sum_i(1+t_i^2)z_i\le B_1'+B_2'$.
\end{claim}
\begin{claimproof}

Write $e^{\widehat b_i}=e^{a_i}+I_i$. Then
$a_i\le\widehat b_i\le b_i$ and $C_i\ge\widehat b_i$.
Truncation can give $C_i<b_i$, so we apply Lemma~\ref{lem:bids}
at $C_i^+=\max\{C_i,b_i\}$.
The pointwise comparison of the Poisson densities gives
\[
 L_{C_i}\le e^{c(C_i^+)-c(C_i)}L_{C_i^+},\qquad
 c(C_i^+)-c(C_i)\le
 \int(e^{b_i}-e^{\widehat b_i})\,d\nu .
\]
Thus in the ordered term of Lemma~\ref{lem:compare} we may use
the discount $e^{-\widehat B_i}$, where
\[
 \widehat B_i=\int(e^{\widehat b_i}-1-b_i)\,d\nu
      =A_i'+\int\Delta_i\,d\nu,\qquad
 \Delta_i=I_i-x_i\ge x_i^2/2.
\]
In particular $A_i'\le\widehat B_i\le B_i'$. The integrability
argument in Lemma~\ref{lem:compare} still uses the original
choice $d_i=l_i=1$ before truncation. The relation between
$e^{C_i}$ and $e^G$ is unchanged, so the variance formula and
nonnegative covariance bound still apply. Since $G$ lies between
$\max_i a_i$ and the original tilt, Claim~\ref{cl:mass} gives
$z_1+z_2\le M(G)\le B_1'+B_2'<m$.

We next bound the sum independently of which column attains
the maximum. Put $T=e^G$, $\psi(y)=e^y-1-y$ and
$W_j^0=\int a_j^2/2\,d\nu$. Since $2x_i\le a_j$,
$I_i\le e^{2x_i}-e^{x_i}\le e^{a_j}-1$, and hence
$\max(e^{a_1},e^{a_2})\le T\le e^{a_1}+e^{a_2}-1$. It follows that
\[
 \frac{(T-e^{a_i})^2}{T}
 \le e^{a_j}+e^{-a_j}-2
 \le\min\{2\psi(a_j),\psi(a_j)+a_j^2/2\}.
\]
The last two estimates use $\sinh y\ge y$ and
$e^{-y}\le1-y+y^2/2$ for $y\ge0$. Integration gives
$z_i\le A_j'$ and $2z_i\le A_j'+W_j^0$. As $t_i^2\le1$,
\[
 \sum_i(1+t_i^2)z_i
 \le\sum_i(A_j'+t_i^2W_j^0)
 \le\sum_i\widehat B_i\le B_1'+B_2'.
\]

To combine the two discounts, put $f(y)=y-y^2/2$. The discount
in column $i$ is at least
\[
 \begin{aligned}
 &(1-d_i)U_i(1-e^{-A_i'})+d_iF_i^*(1-e^{-\widehat B_i})\\
 &\qquad\ge (U_i+e_i)f(A_i')+
             (1-m)d_iF_i^*(\widehat B_i-A_i')
 \ge H_i^0 f(A_i')+q_i W_j^0 .
 \end{aligned}
\]
Here $e^{-y}\ge1-m$ on $[0,m]$. Pair the second term with
the first term of the opposite column. Since $q_i\le(1-m)H_j^0$
and $f'\ge1-m$ on this interval, we have
\[
 \begin{aligned}
 H_j^0 f(A_j')+q_iW_j^0
 &\ge H_j^0 f(z_i)+q_i(A_j'-z_i+W_j^0)\\
 &\ge H_j^0 f(z_i)+q_i z_i\ge H_i f(z_i).
 \end{aligned}
\]
Summing and applying the \hyperref[pt:three]{necessary inequality}
proves the claim.
\end{claimproof}

\phantomsection\label{pt:stairs}%
It remains to choose both fractions on the same window.
For each column take a finite subdivision of $[0,m]$.
On an interval choose constants $0<d_i\le l_i\le1$,
with $l_i$ nondecreasing along the intervals. At a shared endpoint
use the interval on the right, except at $m$ where we use the
last one. For the unpaired rows of Lemma~\ref{lem:quadratic}
use the same \hyperref[pt:saving]{saving coefficient} $\rho$ for both columns.
For the paired rows take $d_1=l_1=1$ and use the paired saving
on each interval of the second column. In either case write
$\sigma_i(z)=\rho z$ for the saving on the interval being tested.
For Lemma~\ref{lem:central} use Claim~\ref{cl:truncate} with
$H_j^0=U_j$ and put $\sigma_i(z)=H_i(z-z^2/2)$.
Then $H_i$ involves only the parameters of column $i$ and
the fixed price $U_j$.

The certificate gives upper bounds $K_i$ satisfying
\[
 \begin{aligned}
 (F_i^*-U_i)d_i+R'_i v(d_i,l_i,z)-\sigma_i(z)&\le K_i,\\
 U_1+U_2+K_1+K_2&<P_0 .
 \end{aligned}
\]
On each interval the first left-hand side is convex in $z$,
so it suffices to check the two endpoints. For paired rows
take $K_1=0$ and check only the second column.

There is a dependence to resolve. The prescribed value of $l_i$
depends on $z_i$, but $z_i$ is determined by the common tilt $G$
and hence by both $l_1,l_2$. Extend $l_i$ constantly above $m$. Starting
at $(0,0)$, form $G$ from the current parameters, using the
truncated formula for Lemma~\ref{lem:central}. Compute both $z_i$
and replace the pair by $(l_1(z_1),l_2(z_2))$. The initial
calculation uses only $G$, so no division by zero occurs.
In both formulas $G$ increases with each $l_i$. For $G\ge a_i$
the derivative of $e^G(1-e^{a_i-G})^2/2$ with respect to $G$
is $(e^G-e^{2a_i-G})/2\ge0$. The iteration is therefore
nondecreasing in a finite set and reaches a fixed point.
For paired rows start at $(1,0)$ and fix the first coordinate.

Choose $d_i$ from the resulting intervals. The choices depend
only on the intensity and the mark functions. At the fixed point
$z_i<m$ by Claim~\ref{cl:mass}, also for the truncated choice
as shown in Claim~\ref{cl:truncate}. Substitution gives
$P_0\le U_1+U_2+K_1+K_2+o(1)$. This contradicts the strict
comparison above as the windows increase. The strict gaps in
the two mass cases are uniform over the windows, so the argument
also applies if the cases alternate.

\section{Verification of the bound for unequal orders}\label{sec:finish}

We first verify the prices and then construct the function $F$
in Lemma~\ref{lem:descent}. Section~\ref{sec:diagonal} uses the
same $F$ with new prices at the initial diagonal step. All
terminating decimals denote exact rational numbers.

We group the new families according to the estimates used.
Each family has two endpoint quadruples and the fixed weights
and bounds of Section~\ref{sec:limit}. The
\hyperref[pt:records]{tables in Appendix~\ref*{app:replay}} specify
the parameters and the order of the tests.

\begin{claim}\label{cl:new}
Every common interpolation in each of the $4334$ two-column
families below gives an admissible plan.
\end{claim}
\begin{claimproof}
Each family has twelve tests, one for each ordering of the
variances and each of the six bands. A case is one step of the
quadratic table for that test. The column headed $m=0$ counts
cases settled by the large-mass inequality alone. The last
column gives a lower bound for the gap in the strict comparisons
after rounding, in units of $10^{-18}$.
\begin{center}\small
\setlength{\tabcolsep}{4pt}
\begin{tabular}{@{}llrrrrr@{}}
\toprule
Group & Estimates & Families & Tests & Cases & $m=0$ & Gap\\
\midrule
I & Four steps &492&5904&23616&11128&18552152505\\
II & Seven steps &354&4248&29736&14768&31192306448\\
III & Seven steps &1&12&84&0&2158632250810\\
IV & Paired rows &373&4476&43414&23269&6158541859\\
V & Parallel tangents &446&5352&52733&29300&23636004832\\
VI & As in IV &195&2340&22467&15658&37793399347\\
VII & As in V &1193&14316&140576&98219&35204618428\\
VIII & Refined pairs &1211&14532&141687&101472&4002680793\\
IX & Central rows &69&828&9522&0&56401149432\\
\bottomrule
\end{tabular}
\end{center}
Group I uses $d_i=l_i$. Groups II and III allow $d_i\le l_i$.
Beginning with group III we also use the chord bound for the
regular cost. Groups IV and V use the ten-step table except in
$265$ and $347$ tests, respectively, where we use the paired
estimates of Lemmas~\ref{lem:paired} and~\ref{lem:newlines}.

For groups VI and VII we adjust the weights, prices and thresholds
on shorter intervals, retaining the tests from IV and V,
respectively. These groups have $195$ and $1179$ paired tests.
Group VIII uses the same procedure starting from V, with the
refinements of Lemma~\ref{lem:newlines} in its $1211$ paired
tests. In all three groups we check the inequalities again with
the new parameters.

Group IX covers $[.500,.520]$ and, by reflection, $[.480,.500]$.
We apply Claim~\ref{cl:rotation} to the regular cost and use the
refined tables of Lemma~\ref{lem:central}. They give
$1+1+21+19+19+8=69$ steps per variance order. Each strength
is at most $.34$. In units of $10^{-18}$ the minimum gaps for
the large-mass and small-mass tests are at least $56401149432$
and $127963690121$, respectively.

To see why the checks suffice, suppose that some interpolation
fails. Section~\ref{sec:limit} supplies the two marginal laws and
the windows. The endpoint price inequalities imply $D_i^*\le D_i$
throughout the interpolation, and each density is at least its
minimum over the endpoints. The order and the smaller variance
select one of the twelve tests. By \hyperref[pt:bands]{Section~\ref*{sec:rates}} its
Fourier bound applies to these laws. One of
Lemmas~\ref{lem:quadratic}, \ref{lem:central}, \ref{lem:paired}
and~\ref{lem:newlines} now supplies a step and a coefficient
$\lambda$ valid for every window.

For each possible step we check the upper prices and the
\hyperref[pt:saving]{large-mass inequality}. If $m>0$ we also
check the two \hyperref[pt:stairs]{interval inequalities}.
The paired tests of groups V, VII and VIII use the refinement
for short intervals. For group IX we check the coefficient
condition of Claim~\ref{cl:truncate} on every interval.
The $52594631$ mixture intervals require $105189262$ endpoint
comparisons. Convexity extends the bounds to each full interval.
The \hyperref[pt:stairs]{fixed point argument} realizes both
choices simultaneously. The positive gaps in the table thus
contradict the \hyperref[pt:three]{necessary inequality for failure}.
\end{claimproof}

\phantomsection\label{pt:polygon}%
With admissibility established, we construct the function $F$
in Lemma~\ref{lem:descent}. Put $S=10^{12}$ and $M=51200$.
The knots of $F$ in the left half are $i/M$ with
$i=0,512,513,\ldots,25600$. Use reflection on the right and
linear interpolation between successive knots.
The first two heights in units of $1/S$ are $10050335874$
and $56001534375$. The tangent to the binary entropy function at
$.01$ has intercept $\log(100/99)$ and slope $\log 99$. At both
$0$ and $.01$ the given heights strictly exceed the corresponding
values of this tangent, by the positive exponential series.
By concavity of entropy this proves the required strict inequality
on $[0,.01]$.
Examples of the resulting heights are
\[
 \begin{array}{c|rrrrr}
 \ell/k &6/19&1/3&3/7&2/3&1\\ \hline
 SF(x)&451653890485&459617809448&494473465877&534012285357&544421297514
 \end{array}.
\]

For each of the $25088$ pieces from $.01$ to $1/2$, the
certificate specifies the starting degree $z_I$ and a list of
consecutive closed degree intervals ending at one. In $6926$
pieces the starting degree is positive, and
$(1-z_I)e^{L_I}>1$ holds in each of them.
Each interval specifies an orientation of the colors. Write
$d'=d$ or $d'=1-d$ accordingly. One-column records have fixed
prices. For a two-column record let $D_0$ be its terminal degree
and $p_0$ its initial red threshold. Use the common interpolation
with $v=(d'-p_0-100/S)/(D_0-p_0-100/S)$.
The denominator is positive. At both endpoints of the degree
interval we check $0\le v\le1$ and the strict degree inequalities
of Section~\ref{sec:descent}. All these conditions extend to
the entire interval by affinity.

At each degree endpoint the price $P$ and weight $m$ give
a support intercept
\[
 B_m(P)=S^{-1}\left\lceil
 S\max\left\{0,\max_{\substack{y<1\\ y\text{ a knot}}}
          \frac{mF(y)-Py}{1-y}\right\}\right\rceil ,
 \qquad P\ge mF(1).
\]
Use $b=B_1(a)$ and $e=B_u(c)$. Both supports hold
at every knot and hence between knots. Linearly interpolate
the two intercepts between degree endpoints. Because the
prices also interpolate, both supports remain valid.
The difference between the right and left sides of the strict
descent inequality is affine in the ratio $x$ for fixed $d$, and
affine in $d$ for fixed $x$. Its value anywhere in the rectangle
is therefore a convex combination of its values at the four
corners. This is why checking only those corners suffices.

Claims~\ref{cl:old} and~\ref{cl:new} give the admissibility
conditions in the first part of Lemma~\ref{lem:descent}. At the
$12658084$ corners of the rectangles just described, the minimum
gap after division by $1+w+u$ is
$\frac{6039545030006829}{13310888130102400000000000}>0$. Thus
$\log R(k,\ell)\le(k+\ell)F(\ell/(k+\ell))+O(1)$ for all
positive integers $k,\ell$.
In particular $2F(1/2)=1.088842595028$. We keep this function
for the two remaining pairs of orders, and use the second part of
Lemma~\ref{lem:descent} to improve the estimate at the initial pair.

\section{The diagonal bound}\label{sec:diagonal}

We now improve the initial diagonal step in two ways. A second
Gaussian comparison constrains the same two linear upper bounds
as the first, reducing the quadratic penalty. Comparing the
columns simultaneously then lets us retain the full value
$H_i^0=U_i+e_i$ in Claim~\ref{cl:truncate}.

Order the columns as in Section~\ref{sec:limit}. The following
table assigns a row to each possible value of $\operatorname{Var}Y$.
The last column counts intervals for $\lambda$. All endpoints
are included.
\begin{center}\small
\setlength{\tabcolsep}{4.6pt}
\begin{tabular}{@{}crrrrrrrr@{}}
\toprule
$\operatorname{Var}Y$ & Row & $s$ & $t$ & $\zeta$ & $V$ &
 $\beta$ & $\sigma_*$ & Steps\\
\midrule
$[0,.055]$    &5   &.280&.060&0     &.87795122&--&--&1\\
$[.055,.140]$ &22  &.300&.180&0     &.89225057&--&--&1\\
$[.140,.215]$ &101 &.290&.230&0     &.89361000&--&--&11\\
$[.215,.240]$ &104 &.284&.252&0     &.89570700&.037&.310&37\\
$[.240,.252]$ &102 &.280&.260&.004  &.89636700&.024&.290&37\\
$[.252,.285]$ &103 &.282&.282&0     &.90112600&0&.234&37\\
$[.285,.340]$ &47  &.280&.280&0     &.90049343&0&.234&13\\
$[.340,5]$    &58  &.320&.340&$-.03$&.92898485&--&--&8\\
\bottomrule
\end{tabular}
\end{center}

\begin{claim}\label{cl:perturb}
For an independent standard normal $Z$ and $0\le\sigma\le.63$,
$\E_Z H(e^{\sigma Z},e^{s\sigma Z})\ge V$.
In row 101 the same range gives
$\E_Z H(e^{\sigma Z-\delta},e^{s\sigma Z+\delta})\ge W$ with
$\delta=.0075$ and $W=.893800$. In each row with $\sigma_*$
specified we also have $\E_Z H(e^{t\sigma Z},e^{\sigma Z})\ge V-\beta\sigma^2$
for $0\le\sigma\le\sigma_*$.
\end{claim}
\begin{claimproof}
Adding $\sigma Z$ to $X$ or $Y$ increases the corresponding
variance by $\sigma^2$ and leaves the nonzero spectral scales
unchanged. The first assertion for rows 5, 22, 47 and 58 follows
from \hyperref[pt:bands]{Section~\ref*{sec:rates}}. In all rows
$\operatorname{Var}X+.63^2\le4.9869<5$.

We specify the domains of the additional
\hyperref[pt:fouriercheck]{Fourier estimates in Appendix~\ref*{app:replay}}. On
a band $[L,U]$ use $[L,5]$ and $[L,U]$ for the two variance ranges.
The spectral scales in the first column are at most one. In row 101
the scales in the second column are at most $.656$, since
$.656^2\ge2U$. The Fourier estimate at shifts $0$ and $.015=2\delta$
gives the first two assertions for this row.

For rows 104, 102 and 103, use the scale bound $.825$ for the
second column. Write $v$ for its variance after the perturbation.
The respective upper bounds $U+\sigma_*^2$ are $.3361,.3361$
and $.339756$. To apply the extremal theorem
of~\cite[Section~56]{Sukh}, fix $\sigma$ and minimize the
unmodified expectation with the second variance in
$[L,U+\sigma^2]$. On the extremal laws the \hyperref[pt:fouriercheck]{Fourier calculation} bounds the expectation plus
$\beta(v-U)_+$ below by $V$ throughout $[L,.340]$, where
$y_+=\max(y,0)$. On the smaller interval the correction is at
most $\beta\sigma^2$. For noise in the first column use $v\le U$,
so the correction vanishes. This is why the extremal theorem
is needed only for the original expectation.

In row 47 the perturbed second variance is at most $.394756$.
If the smaller variance is at most $.340$, order the perturbed
pair by variance and use row 47 of \hyperref[pt:bands]{Section~\ref*{sec:rates}}.
Otherwise use the auxiliary comparison on $[.340,.395]$ with
scale bound $.889$ and lower bound $.900494>.90049343$.
In either case the smaller scale bound follows from the variance
formula in Section~\ref{sec:limit}. Interchanging the variables
does not change the expectation since $s=t$ and $\zeta=0$.
\end{claimproof}

For rows 5, 22 and 58 take the steps and $\alpha$ of
Lemma~\ref{lem:central} and set $\theta=1$. The other five tables
are specified below. In each file the successive pairs in
\texttt{steps} give $(1000L_i,1000R_i)$, with $L_0=0$.
The two counts refer to the rectangles excluded by the first
and the additional comparison, respectively. The last column is
a lower bound for the strict gap in units of $10^{-12}$.
\begin{center}\small
\begin{tabular}{@{}rrrlrrr@{}}
\toprule
Row&$\alpha$&$\theta$&Table&First&Additional&Gap\\
\midrule
101&.17&1&\path{a67.py}&1122&260&4021077\\
104&.08&.60&\path{x64.py}&2978&1099&488\\
102&.08&.60&\path{y64.py}&2989&1038&24566\\
103&.08&.45&\path{z64.py}&2760&1119&190641\\
47 &.17&1&\path{sym47.py}&1834&297&122819\\
\bottomrule
\end{tabular}
\end{center}

\begin{lemma}\label{lem:twoaxes}
For every pair of independent marginal laws in the selected row
there are a step $[J,L]=[L_{i-1},L_i]$ and
$\lambda\in[J,L]\cap[0,V]$ such that, for all $x,y>0$,
\[
 H(x,y)\ge\lambda x+(V-\lambda)y
 -R_i\big((x-y)^2+\alpha(\theta x+(1-\theta)y-1)^2\big).
\]
\end{lemma}
\begin{proof}
Lemma~\ref{lem:central} gives the assertion for rows 5, 22 and 58.
For the remaining rows put $D_0=x-y$, $E_0=\theta x+(1-\theta)y-1$
and $R=R_i$. As in the \hyperref[pt:directions]{proof of
Lemma~\ref*{lem:quadratic}}, two opposite
failures give two linear upper bounds for $H$ everywhere. Their
coefficients can be increased to
\[
 (\lambda-u,V-\lambda+u+ku^2),\qquad
 (\lambda+v+jv^2,V-\lambda-v)
\]
with $0<u\le\lambda$, $0<v\le V-\lambda$, provided that
\[
 (1+\theta ku)^2+(ku)^2/\alpha\le4Rk,\qquad
 (1+(1-\theta)jv)^2+(jv)^2/\alpha\le4Rj.
\]
Indeed, if the second coefficient of the first bound were already
at least the proposed value, the violation would be at most
$u(1+\theta ku)D_0-ku^2 E_0-ku^2-R(D_0^2+\alpha E_0^2)\le0$ by completing
squares. Interchange the variables for the second
inequality.

We now exclude the simultaneous existence of the two lines.
Use the \hyperref[pt:cells]{same rectangles}, starting with six
equal divisions of each axis. In the three rows with $37$ steps
we may also discard a rectangle if $v_0>V-J$ and cap $v_1$ by
$V-J$. The two curvature inequalities are checked at the upper
bounds for $u,v$. Each inconclusive rectangle is divided into
four closed rectangles. For example, the first two steps of
row 101 have $(L,R)=(.445,1.210),(.455,1.230)$.

For the first comparison put $\xi=s$ and $b=0$. For noise in
the second column interchange $u,v$ and $k,j$, replace $\lambda$
by $V-\lambda$, and take $\xi=t$, $b=\beta$. Write
\[
 w_*=u+v,\quad \tau=hw_*=(1-\xi)\sigma,\quad
 K=\frac{1+\xi}{2(1-\xi)},\quad B=\frac{\xi^2}{2(1-\xi)^2},
 \quad \eta=K\tau^2,\quad f=B\tau^2 .
\]
For $p=\Phi(-c)$, $D=\Phi(c)-\Phi(c-\tau)$ the two cuts of
the \hyperref[pt:exclusion]{Gaussian comparison} give the following necessary conditions.
In the first case $u\ge v$ we have
\[
 Dw_*\le V(1-e^{-f})+\eta[\lambda-pu+(1-p)v]
       +pku^2+(1-p)jv^2+b\sigma^2 .
\]
In the second case $v\ge u$ the corresponding condition is
\[
 \begin{aligned}
 Dw_*\le{}& V(1-e^{-f})+(e^\eta-1)[\lambda-(1-p)u+p(v+jv^2)]\\
          &+(1-p)ku^2+pjv^2+b\sigma^2 .
 \end{aligned}
\]
Indeed the cost of perturbation is divided by an exponential
at least one. In the first case the missing factor $e^{-\eta}$
in the first term can only increase that term. After division
by $w_*^2$ the new cost is simply $bh^2/(1-\xi)^2$.
For $\tau_i=hw_i$, the three longer tables use
\[
 \begin{aligned}
 D/w_* &\ge \phi(c)h\left(1+c\tau_0/2-\tau_1^2/6+
    (1-\tau_1^2/6)\tau_0^2(c-\tau_1/2)_+^2/6\right),\\
 (1-e^{-f})/w_*^2 &\le Bh^2(1-B\tau_0^2/2+B^2\tau_1^4/6).
 \end{aligned}
\]
For the first inequality integrate
$e^z\ge1+z+z^2(1+z/3)/2$ with $z=cr-r^2/2$, $0\le r\le\tau$.
Here $1+z/3\ge1-\tau_1^2/6$ and
$z^2\ge r^2(c-\tau_1/2)_+^2$. The second follows by Taylor's
inequality. The other two tables use the simpler estimates of
the \hyperref[pt:cells]{rectangle test}.

In these tests $hw_1\le(1-\xi)\sigma_{\max}$ with
$\sigma_{\max}=.63$ or $\sigma_*$ as appropriate and $K\tau_1^2<1$.
We use $e^\eta-1\le\eta/(1-\eta/2)$. Bound all terms as in
the \hyperref[pt:cells]{rectangle test}, retaining $\lambda$ in the bracket.
The necessary inequality is then affine with positive coefficient
of $\lambda$ on the right. It yields a lower bound on $\lambda$
throughout the rectangle. If this exceeds $\min(L,V-v_0)$
the rectangle is excluded. Otherwise it gives an upper bound
for $V-\lambda$ in the second comparison.

Row 101 instead uses the shifted estimate of Claim~\ref{cl:perturb}.
It is needed only for $v\ge u$ and $w_0>0$. With the second cut,
divide by $e^{f+\delta}$ and put
$A=\lambda-(1-p)u+p(v+jv^2)$. We obtain
\[
 Dw_*\le (1-p)ku^2+pjv^2+V-We^{-f-\delta}
                     +(e^{\eta-2\delta}-1)A .
\]
Write $P=V-W(1-\delta+\delta^2/2-\delta^3/6)$,
$e_0=1-2\delta+2\delta^2$. Since $A\ge0$, the last two terms
are at most $P+Wf-(1-e_0)A+e_0\eta A/(1-\eta/2)$. For the negative term bound
$A-\lambda$ from below by
$\min_{r\in\{a,b'\}}r[p_--(1-p_-)y]+p_-ja^2$, where
$[a,b']$ is the interval for $\max(u,v)$ and $[x,y]$ the
interval for the ratio. Use the upper bound of
the \hyperref[pt:cells]{rectangle test} for the positive term. After division
by $w_*^2$, the resulting bound is affine in each of
$\lambda$ and $1/w_*^2$ separately. Thus we need only the
four corners of their ranges. All comparisons in the table
are strict. The largest subdivision parameter is $768$.

For completeness the penalties need not increase from step to
step. If there is no successful coefficient, the two relatively
open failure sets partition each step. The first step must have
failure throughout at $x<y$, as in the \hyperref[pt:junction]{connectedness argument}.
At a junction an increased penalty cannot introduce failure
at $x>y$, and a decreased penalty preserves failure at $x<y$.
Since $\theta,\alpha$ are fixed, either way the same direction
persists on the next step. At $\lambda=V$ it is impossible.
\end{proof}

\phantomsection\label{pt:both}%
We apply the two comparisons to each of the $100$ families
covering $[.500,.522]$.
The price inequalities at both endpoints and the variance bound
$2\mu_i K_{p_i}(.12)/.12^2\le4.59$ are checked as in
the proof of Claim~\ref{cl:new}. A failed plan would give one of the
two variance orders, one of the eight rows and a step of
Lemma~\ref{lem:twoaxes}. We describe the tests for that step.

Let $g>0$ be the second multiplier and use $(g_1,g_2)=(1,g)$
in variance order. Put
\[
 r=\frac{r_0}{\theta+(1-\theta)g},\qquad
 \ell_0=\begin{cases}J&g\le1,\\ L&g>1.\end{cases}
\]
In rows 104, 102 and 103 use $r_0=.988$. Elsewhere use $r_0=1$
except on the families contained in $[.51428125,.51603125]$,
where we use $.998$ for rows 5 and 22 and $.994$ for rows 101,
47 and 58. Both ends of this subinterval are division points.
Apply the lemma at $(rQ_1,rgQ_2)$, divide by $r$ by homogeneity,
and take expectation under the common change of measure.
The two $Q_i$ have mean one, and the covariance contributes
$2rRg(1-\alpha\theta(1-\theta))\operatorname{Cov}_G(Q_1,Q_2)\ge0$
to the lower bound. Thus the \hyperref[pt:three]{necessary inequality} applies with
\[
 \begin{aligned}
 P_0&=gV+(1-g)\ell_0
       -R\big(r(1-g)^2+\alpha(1-r_0)^2/r\big),\\
 R'_1&=rR(1+\alpha\theta^2),\qquad
 R'_2=rRg^2(1+\alpha(1-\theta)^2).
 \end{aligned}
\]
Using the upper endpoint when $g>1$ is essential because $1-g$
then has negative sign.

For both columns take the same $N$ intervals with endpoints
$Z_0=0$, $Z_1=10^{-6}$ and $Z_{h+1}=S^{-1}\ceil{1.06 S Z_h}$
for $h\ge1$.
Set $m=Z_N$ and $M_0=S^{-1}\floor{S(1+\min_i t_i^2)m}$.
All lists have $0<m\le M_0<1$. If $B_1'+B_2'\ge M_0$,
the \hyperref[pt:saving]{large-mass test} uses the threshold
$M_0$ and the original, untruncated change of measure. We verify
$\max(F_1^*,F_2^*)+e^{-M_0}\min(F_1^*,F_2^*)<P_0$. Otherwise use the truncated
change of measure.
Claim~\ref{cl:truncate}, with threshold $M_0$, gives
$(1+\min_i t_i^2)(z_1+z_2)<M_0$, so $z_1+z_2<m$.
The proof of this last bound uses only the pointwise estimates
of the claim and holds for every pair of tilt parameters.
The \hyperref[pt:stairs]{fixed point iteration} therefore chooses
both intervals simultaneously.

Put $e_i=d_i(F_i^*-U_i)$ and $f(z)=z-z^2/2$. At this fixed
point take $H_i^0=U_i+e_i$ in Claim~\ref{cl:truncate}.
The condition $d_iF_i^*t_i^2\le U_j$ is checked on every interval.
Define
\[
 K_i(z)=e_i+R'_i v(d_i,l_i,z)
      -\big[U_j+(1-M_0)d_iF_i^*t_i^2\big]f(z).
\]
A failure requires
\[
 P_0\le U_1+U_2+K_1(z_1)+K_2(z_2)
       -e_1 f(z_2)-e_2 f(z_1)+o(1).
\]
The two subtracted terms are the gain from retaining both discounts.

On each interval $K_i$ is convex. To bound the last display,
group the intervals by their left endpoints. Start a new group
at the first grid point at least $10^{-6}$ times each of
\[
 0,\ 450,\ 1500,\ 2200,\ 3000,\ 3800,\ 4600,\ 5500,\ 6600,\
 8000,\ 10000,\ 14000,\ 20000,\ 40000 .
\]
In a nonempty group $I$ let $C_i(I)$ be the maximum of $K_i$
over both endpoints of its intervals, $p_i(I)$ the smallest
$e_i$ and $s_i(I)$ the smallest left endpoint. Since $e_i\ge0$
and $f$ is increasing and nonnegative on $[0,M_0]$, it suffices
to check, for every pair $I,J$,
\[
 U_1+U_2+C_1(I)+C_2(J)
       -p_1(I)f(s_2(J))-p_2(J)f(s_1(I))<P_0 .
\]
Each test uses $145$ steps per variance order. In the $29000$
cases there are $11007076$ mixture intervals and $5637234$
pairs of groups. The certified gaps for large and small mass
are respectively at least $30728482409/10^{18}$ and
$14577199331/10^{18}$. These gaps are uniform as the windows
increase, contradicting the necessary inequality in either
case. This proves admissibility for every interpolation in
the $100$ families.

\begin{proof}[Proof of Theorem~\ref{thm:main}]
For $d\ge.522$ the \hyperref[pt:newdata]{degree cover in
Appendix~\ref*{app:replay}} uses
earlier admissible records and one further family on $[.540,.541]$.
For this last family we keep the two weights and the test lists of
record $419$ of block $206$, replace $SD_1$ by
$\floor{.998SD_1}$, and keep $D_2$. At either endpoint put
$p=d-100/S$, $q=1-d-100/S$ and round
$-w\log D_1-\log p$ and $-w\log D_2-u\log q$ up to multiples
of $1/S$ for $a,c$. The calculation for group V in
the proof of Claim~\ref{cl:new} verifies all $120$ cases again, with
$36414$ mixture intervals and minimum gap at least
$835446793567093/10^{18}$.

Together with reflection there are $252$ intervals covering
$[0,1]$. The \hyperref[pt:polygon]{endpoint formula}
gives, over the $504$ endpoints,
$\rho=\max\frac{a+B_1(a)+c+B_u(c)}{1+w+u} =\frac{1210391696377}{1112685892435}$.
The maximum occurs at $d=.51478125$ for the family on
$[.51471875,.51478125]$ and at $.48521875$ by reflection.
In the first orientation the data are
\[
 \begin{aligned}
 (Sw,Su)&=(373621911263,851749873607),\\
 (Sa,Sc)&=(1006277661422,920873047392),\\
 (SB_1(a),SB_u(c))&=(277938903073,215693780867).
 \end{aligned}
\]
The two maximizing knots have indices $13656$ and $10952$.
The supports interpolate as before. Taking
$\Lambda_0=1.087810769065$ gives
$\Lambda_0-\rho=\frac{19728620931}{44507435697400000000000}>0$. The second
part of Lemma~\ref{lem:descent}, with $B=\Lambda_0/2$,
therefore gives the required bound on the limit superior. Finally
\[
 e^{\Lambda_0}\le
 \sum_{j=0}^{37}\frac{\Lambda_0^j}{j!}
 +\frac{\Lambda_0^{38}}{38!(1-\Lambda_0/39)}
 <2.967769822006<2.96777 .\qedhere
\]
\end{proof}

\section*{Acknowledgments}
We thank Arhan Canli for sharing his note, certificate data and
checker modifications after the first version appeared. His suggestions to
iterate the construction and use reciprocal ratios concerned the
earlier density argument.
We used OpenAI Codex to assist with the mathematical argument,
the search for numerical parameters, the verification programs and
the preparation of the manuscript.

\appendix
\section{Sources and verification of the finite inequalities}\label{app:replay}

The numerical certificate in \path{anc/} contains the programs,
integer tables and reference output. With Python 3.11 or later
and assertions enabled, run the following commands from the
directory containing \path{replay.py}.
\begin{verbatim}
python -B replay.py theorem
python -B replay.py conditional
\end{verbatim}
The first command checks the finite inequalities for
Theorem~\ref{thm:main}. The second checks the additional
inequalities for the remark, using the same function $F$.
Both commands run offline. To inspect the tables, run
\texttt{python -B replay.py unpack tables} with a new directory
\path{tables/}. The paths in the following table are relative to
that directory. Each argument runs the indicated part separately.
\begin{center}\small
\begin{tabular}{@{}lll@{}}
\toprule
Argument & Calculation & Programs\\
\midrule
\texttt{prior} & Earlier records, groups I--V & \path{base/inputs/check.py}\\
 & Groups VI--VIII and $F$ & \path{base/last42.py}, \path{base/check47.py}\\
 & Group IX & \path{base/check49.py}, \path{base/order49.py}\\
\texttt{spectral} & Claim~\ref{cl:perturb} & \path{spectral54.py}, \path{spectrum64.py}\\
\texttt{quadratic} & Lemma~\ref{lem:twoaxes} & \path{parameters67.py} and its five tables\\
\texttt{prices} & Diagonal comparison & \path{central67.py}, \path{audit67u.py}\\
\texttt{conditional} & Appendix~\ref{app:translations} & \path{check68.py}, \path{audit68.py}\\
\bottomrule
\end{tabular}
\end{center}
The final diagonal comparison is the one computed by
\texttt{prices}. The preliminary diagonal output from
\texttt{prior} is used only to check the earlier certificate.

\phantomsection\label{pt:sources}%
We give the precise sources of the inputs to the proof. For
Sukhatankar~\cite{Sukh} we use revision \texttt{f1ae579}, with
manuscript \path{RamseyLean/Paper/ramsey-proof.tex} under
\path{diagonal-ramsey-2.9921/}. The Lean files cited below are
relative to \path{RamseyLean/Subthree/} for~\cite{Sukh} and
to \path{revision3/} at revision \texttt{7d6658d} for
Grenfell~\cite{Pool}.

A plan of~\cite{Sukh} includes the auxiliary intercepts for the
function in \path{Profile.lean}. For such a plan, the condition
\path{Plan.Admissible} of \path{Exposure.lean} excludes witnesses
with large row sums at the prescribed scales.
The implication we use is \path{Plan.choose_scale} in
\path{Initial.lean}. With parameters $\gamma$ and $\xi$ it gives
$m\le\gamma N$ and $\delta\le\xi$ uniformly in the graph and $W$,
and the bound \path{Small} in \path{Descent.lean} with exponent
$\xi N$. Its hypotheses \path{Maximal} and \path{Priced} in
\path{Score.lean} and \path{History.lean} are precisely positivity
and maximization at the current pair, followed by the continuation
inequality in Section~\ref{sec:plans}. The maximum argument
there is also given by \path{Scale.obtain_max} in \path{Score.lean}.
Thus the cited admissibility condition implies our row estimate
and hence, by Lemma~\ref{lem:transfer}, our walk inequality.

For Claim~\ref{cl:old}, \path{Linked} in \path{Geometry.lean}
fixes $w,u$, and \path{Interpolates} in \path{Continuum.lean}
uses the same parameter for $p,q,a,c$ (the field \texttt{z}
denotes $q$). Both definitions in~\cite{Sukh} leave the
auxiliary intercepts free. The following three results give
\path{Plan.Admissible}.
\begin{enumerate}[label=\textup{(\roman*)}]
\item A row or pair from \path{Table.lean}, together with the
weight and interpolation conditions, gives \path{Listed} of
\path{Listed.lean}. Apply \path{Subthree.listed_price}
in \path{Pool/ListedPrice.lean} of~\cite{Pool}.
\item The further one-column records belong to the list
\path{FineSolo.extendedOffers} in \path{Fine/Solo.lean}
of~\cite{Pool}. Use \path{FineSolo.admissible} there, with
the same row at both ends.
\item For a pair in \path{Heat/Spans.lean} of~\cite{Pool},
\path{Heat.Scalar.checked} in \path{Heat/Inputs.lean} and
\path{Heat.Schedule.unconditional} in \path{Window/Final.lean}
give the two hypotheses of \path{Heat.Scalar.upgrade} in
\path{Heat/Reduction.lean}. Its conclusion \path{Upgrades} in
\path{Heat/Pay.lean} applies to each common interpolation of a
pair in \path{Heat.Proof.upgraded}.
\end{enumerate}

\phantomsection\label{pt:law}%
If the walk inequality fails, the implication above rules out
\path{Plan.Admissible} for any choice of the auxiliary intercepts.
We use the following chain of results of~\cite{Sukh}, also used in
\path{Heat/Reduction.lean} of~\cite{Pool}.
\begin{enumerate}[label=\textup{(\roman*)}]
\item \path{of_failure} in \path{Sequence.lean} supplies a sequence
of witnesses. \path{Run.has_limit} in \path{RunDeletionProof.lean}
and \path{HasLimit.lift} in \path{RunLimitRepresented.lean}
give a representation of the joint limit. The condition
\path{Uses} in \path{JointSound.lean} identifies the regular costs,
and \path{Calibrated} in \path{Bridge.lean} gives the factors $D_i^*$.
\item \path{Represented} in \path{RecordBridge.lean} and
\path{WithWindows} in \path{WindowBridge.lean} supply the hypotheses
of \path{Lift.select_windows} in \path{Fibres.lean}. This result
selects one conditional parameter before the window, color, test
strength and deletion order are specified. At this parameter
\path{OnFibre} in \path{Bridge.lean} gives the spectra and
association of \path{Scales.lean} and \path{Association.lean}.
The single-column estimates appear in \path{SingleTests.lean}.
\item The conditions on the window noise in \path{Fibres.lean}
are \path{Local} and \path{Exhausts} in \path{Local.lean} and
\path{Outside.lean}. The factorial moment identity is
\path{Background} in \path{Background.lean}, with ordered
positions as in \path{Points.lean}. For Lemma~\ref{lem:bids},
\path{Available} in \path{BranchBound.lean} supplies both tests
for the same \path{Model.colour} of \path{RamseyLean/Reduction.lean}.
The ordered inequalities and their summation are \path{Prices}
in \path{Windows.lean} and \path{Prices.full} in
\path{Generating.lean}.
\end{enumerate}
For the corresponding comparisons see also \path{Direct.lean}
of~\cite{Sukh} and \path{Window/Branch.lean} and
\path{Window/Remove.lean} of~\cite{Pool}.

The selection and its cost in Section~\ref{sec:rates} are defined
in \path{Selector.lean} and \path{Charge.lean} of~\cite{Sukh}.
The rate inequality in \path{Tariff.lean} is supplied by
\path{Heat.Schedule.ratesPaid} in \path{Window/Price.lean}
of~\cite{Pool}. The spectral bands and rows come from
\path{Bands.lean} and \path{Minima.lean} of~\cite{Sukh}.
The assertion \path{checked_pairs} in \path{FullRows.lean}
establishes \path{PairRow.Valid} in \path{FourierRows.lean}
for each row. This is the uniform lower bound for $H(1,1)$
used in \hyperref[pt:bands]{Section~\ref*{sec:rates}}.

\phantomsection\label{pt:records}%
We now locate the data for Claim~\ref{cl:old}. Until we turn to
the diagonal calculation, paths to the earlier data and programs
are relative to \path{tables/base/}. Each entry of
\path{inputs/offers.json} is a triple $(b,n,\mathbf r)$ with
block identifier $b$, record identifier $n$ and parameter vector
$\mathbf r$. The identifiers need not be consecutive.
The $1144$ records come from the following lists.
\begin{center}\small
\begin{tabular}{@{}lrl@{}}
\toprule
Block $b$ & Count & Source of the parameters\\
\midrule
$4\le b\le199$, $b\ne71$ & 578 & \path{Table/Rows*.lean} in~\cite{Sukh}\\
$71$ & 1 & Last entry of \path{Fine/Solo.lean} in~\cite{Pool}\\
$201$ & 526 & Entries indexed by $n$ in the same list\\
$200$ & 39 & Improved pairs in \path{Heat/Spans.lean} in~\cite{Pool}\\
\bottomrule
\end{tabular}
\end{center}
For the first and third rows use zero-based indices. Block $71$
is a replacement. For block $200$ membership is tested by comparing
all parameters of the pair. The $527$ one-column records are drawn
from $537$ entries and the $39$ improved pairs from $159$.

The program \path{inputs/compare.py} compares these records
with the block lists, one-column lists and upgraded spans in
the source archives. For density indices $236$ through $761$ it
decodes the original rates as base-$10^{16}$ digits. It checks
the $57$ retained Fourier rows and $6838$ grid entries, including
empty entries. The thirteen argument indices are
$12,18,22,25,27,29,31,33,34,35,36,37,38$. A grid entry is the minimum positive
raw rate at a density
index no larger and an argument index no smaller. The value
$10^{13}$ represents an unavailable entry and cannot be used
as a bound.

The program \path{compare43.py} also checks the six rows in
Section~\ref{sec:rates}, including rows 47 and 58, against the $62$
rows of \path{Minima.lean}. The file \path{README.txt} in
\path{tables/base/} gives the sources for these optional checks.

The rates are stored in \path{inputs/grid.json}. The directory
\path{inputs/} also contains six Base64 encodings of XZ-compressed
JSON files read by \path{inputs/payload.py}. All numerical inputs
are integers. The parameter vector $\mathbf r$ begins with
$D_0,w,u,p,q,a,b_0,c,e_0$ in units of $1/S$,
followed for a two-column plan by $p',q',a',b_0',c',e_0'$.
We ignore the stored auxiliary intercepts and recompute both
intercepts by the \hyperref[pt:polygon]{support formula} in Section~\ref{sec:finish}.

The nine groups in the proof of Claim~\ref{cl:new} correspond
to the following blocks.
\[
\begin{array}{c|rrrrrrrrr}
 \text{Group}&\text{I}&\text{II}&\text{III}&\text{IV}&\text{V}
 &\text{VI}&\text{VII}&\text{VIII}&\text{IX}\\ \hline
 b&202&203&204&205&206&207&207&211&213
\end{array}
\]
The two parts of block $207$ use tests from blocks $205$ and $206$,
respectively. Each record of blocks $202$--$206$ gives a price
row, $SD_1,SD_2$ and twelve tests.
The file \texttt{new42.json} gives the $1388$ records of block 207.
Each specifies its index, the block and index of the source tests,
the new price row and the two new bounds $SD_1,SD_2$.
The file \texttt{w47.json} gives the $1211$ records of block 211.
Each lists the new index, source index in block 206, new price
row, $SD_1,SD_2$ and a list of array lengths in test and step
order. For rows 8 and 13 select the source steps with indices
$0,2,3,4,5,6,7$ and $0,1,\ldots,6$, respectively, numbered from
zero. Use all steps on the other rows. If necessary extend both
arrays to the recorded length by repeating their last entries.
All costs are checked again with the new table and prices.

The file \texttt{w49.txt} uses the same compressed format for the
$69$ records of block 213. Each record has two tests per band.
The first puts red first in variance order.
For the second we interchange $s,t$, negate $\zeta$ and apply
the multipliers and variance coefficients in the corresponding
color order.

The left-hand heights of the final polygon are in
\texttt{z47.json}. For the first $6926$ pieces, \texttt{b47.json}
gives the initial degree and the single-column record.
For the remaining pieces start with the degree lists in
\texttt{inputs/polygon.txt}. Apply the replacements for $9159$ pieces
in \texttt{a42.json}, then those for $2941$ pieces in
\texttt{a47.json}. The latter take precedence on overlaps.
Each entry gives the block, record index, color reversal flag and
right endpoint. The earlier diagonal list \path{c49.json} has
the same format. We replace it with the
\hyperref[pt:newdata]{degree cover for Theorem~\ref*{thm:main}}.

\phantomsection\label{pt:rounding}%
For the four-, seven- and ten-step comparisons of
Lemma~\ref{lem:quadratic} we use \path{inputs/prior_gauss.py},
\path{inputs/gauss.py} and \path{inputs/dual23.py}, respectively.
The paired comparisons use \path{inputs/dual23.py} and
\path{inputs/dual24.py}, with the refinements in
\path{cells47.py} and \path{paired47.py}. The central comparisons
of Lemma~\ref{lem:central} use \path{gauss43.py}, \path{fine45.py}
and \path{refine48.py}.

For the normal integrals the bounds $3.141592<\pi<3.141593$
give $.398942<(2\pi)^{-1/2}<.398943$.
For $0<c\le1.5$, the degree nine and ten Taylor polynomials
of $e^{-z}$ at $z=0$ bound $e^{-z}$ from below and above
for $z\ge0$ by the sign of the Taylor remainder.
Evaluate at $z=c^2/2$ and integrate with $z=x^2/2$ from
$x=0$ to $c$ to enclose $\phi(c)$ and $\Phi(-c)$.
The programs round these bounds outwards to multiples of
$10^{-6}$. The curvature parameters proposed from floating
point square roots are accepted only after direct rational
verification of the required inequalities.
In the paired comparison, for $0<z<1$ the sum through degree
$14$ bounds $e^z$ from below, and adding twice the first omitted
term gives an upper bound. Use these bounds at half the shift
difference and at the full difference. In the parallel tangent
test we use a lower bound on $\gamma$ in $\beta\gamma$ and
an upper bound on $\gamma$ in the lower bound for $h$.
If the exponent in the error term exceeds $8$ we omit that
test point. Below $-8$ we round the exponent up to $-8$.

For the window comparisons use fixed point arithmetic with
denominator $10^{18}$. For $0\le x\le8$ enclose $e^{x/8}$
through degree $22$, using twice the first omitted term for
the upper remainder. Round down and up at each multiplication
and division, then square three times. For a negative argument
interchange the bounds on taking reciprocals. To enclose a
logarithm, the verifier first proposes endpoints and then
verifies their exponentials against the input in the correct
directions. For Claim~\ref{cl:rotation}, \texttt{density.py} takes
the minimum of the existing upper bound and the available bounds
with $a=i/1000$, $b=j/1000$,
$\floor{1000p}-2\le i\le\floor{1000p}<j\le\floor{1000p}+3$. Use
$236\le i<j\le761$ in block 213. An integer square comparison
certifies the upper bound for the square root, rounded up to a
multiple of $10^{-8}$. All strict tests use integers or rationals.

Each step gives $10^6g$ and one array for each column.
The common length determines $m$ as the last interval endpoint.
Length zero requires only the large-mass test. Endpoints are in
units of $1/S$, starting at zero. The first positive integer
endpoint and the ratio for successive endpoints are given below.
Round up at every step.
\begin{center}
\begin{tabular}{@{}lrrl@{}}
\toprule
Block & First & Ratio & Program\\
\midrule
202&10000&1.08&\path{inputs/full_prices.py}\\
203&200000&1.13&\path{inputs/extra_prices.py}\\
204&2000000&1.04&\path{inputs/extra_prices.py}\\
205&1000000&1.115&\path{inputs/asym_prices.py}\\
206&1000000&1.06&\path{inputs/slope_prices.py}\\
211&1000000&1.06&\path{check47.py}\\
213&1000000&1.06&\path{check49.py}\\
\bottomrule
\end{tabular}
\end{center}
For block 207 use the row of the source group.
In the first group the array entry divided by $500$ gives
$d_i=l_i$. In the other groups divide the entry by $1001$
with quotient $h$ and remainder $b$. Then $l_i=h/500$
and $d_i=l_i b/1000$. Only the sequence of $l_i$ must be
nondecreasing. The same upper prices are used in the positive
terms and the subtractions in the \hyperref[pt:saving]{saving estimate}.
In particular, the difference $F_i^*-U_i$ is taken between
these two chosen rational bounds.
For each column take the maximum of zero and the rounded upper
bounds in the \hyperref[pt:stairs]{interval inequalities}. In the paired case the first
array in variance order represents $d_1=l_1=1$.

For block 213 check the coefficient condition of
Claim~\ref{cl:truncate} by clearing denominators before rounding
$H_i$ down to a multiple of $10^{-18}$. Round $P_0$ and the
subtracted saving down and the positive costs up. The program
\texttt{order49.py} rechecks all $9522$ cases and $3604010$
mixture intervals in decreasing variance order with denominator
$10^{24}$.
To compute supports efficiently, the verifier forms the upper
convex hull of the knots and checks the order of its slopes
and the domination of all knots. On a segment of this hull
the quotient in the intercept formula is monotone or constant.
Its successive differences along the hull change sign at most
once from positive to negative, since the slopes decrease.
After rounding an intercept up, the verifier also maximizes
the linear violation over this hull by a separate slope search.
A nonpositive maximum proves the support inequality at every knot.

\phantomsection\label{pt:newdata}%
For the diagonal step all paths are now relative to
\path{tables/}. The $100$ entries in \path{plans67.json} each
give a \hyperref[pt:records]{price record}, $SD_1,SD_2$ and
$16$ tests. We take the eight rows of Claim~\ref{cl:perturb} in
order, each with red first and then blue first in variance order.
The test stores a row number followed by one triple per step,
consisting of $10^6g$ and two arrays in the original column order.
For an array entry $1001h+b$, $0\le b<1001$, use
$l_i=h/500$ and $d_i=l_i b/1000$. In particular the remainder
specifies the ratio $d_i/l_i$. When blue is first interchange
$s,t$, negate $\zeta$ and apply $g$ to the original first column.
The multiplier and the variance coefficient follow the same column.

The array lengths determine $m$ and $M_0$ by the
\hyperref[pt:both]{subdivision in Section~\ref*{sec:diagonal}}.
The regular costs use Claim~\ref{cl:rotation}. The calculation
rounds $P_0$ down and prices and variance coefficients up on
$10^{-18}\mathbb Z$. For the subtracted terms it rounds down
the lower bounds, including the group minima of $e_i$. The second
program repeats these estimates in variance order at scale $10^{24}$.

Each entry of \path{cover67.json} gives a block, a zero-based
record index, a reflection flag and the right endpoint in units
of $1/S$. This list starts at degree zero. Within this list only,
block $213$ refers to the $100$ new families, replacing the
earlier list in \path{base/w49.txt}. Block $214$ denotes the
single family constructed by \path{bridge56.py}. The other blocks
are $166,169,184,189,195,197,206$. The maximum in
the proof of Theorem~\ref{thm:main} uses record $66$ of the new list.
The direct scan compares $50179$ knots for both supports at
$504$ endpoints, giving $50580432$ comparisons.

\phantomsection\label{pt:fouriercheck}%
We next bound the errors in the Fourier estimates of Claim~\ref{cl:perturb}.
For a complex number $z$ with $\Re z<1$ put
\[
 H_z(c)=\frac{-\log(1-cz)-cz}{c^2}
       =z^2\int_0^1\frac{u}{1-czu}\,du,\qquad H_z(0)=z^2/2.
\]
Use the principal logarithm. By Section~\ref{sec:limit} the log
moment is an integral of $H_z$ against a positive measure of
total mass equal to the variance. We use the extremal theorem
of~\cite[Section~56]{Sukh} for the two independent measures,
with positive multipliers $e^{-\zeta/2},e^{\zeta/2}$ and
$0\le s,t<1$. For a variance interval $[L,U']$ and scale
interval $[0,C]$ it suffices on that side to consider
\[
 aH_z(0)+bH_z(c),\quad 0\le c\le C,\qquad
 \begin{cases}
 a=0,\quad L\le b\le U',\\
 \text{or }a=L-b,\quad 0\le b\le L .
 \end{cases}
\]
We take both choices independently. The first side has $U'=5$
and $C=1$. The following table gives the remaining parameters
and numbers of terminal boxes. The last column is a lower bound
for the excess in units of $10^{-16}$ after all errors.
\begin{center}\small
\begin{tabular}{@{}lrrrrrrr@{}}
\toprule
Row & $L$ & $U'$ & $C$ & $\zeta$ & Target & Boxes & Excess\\
\midrule
101 & .140 & .215 & .656 & 0 & .893610 &17339&33171149\\
101 & .140 & .215 & .656 & .015 & .893800 &19104&75200930\\
104 & .215 & .340 & .825 & 0 & .895707 &31069&21515047\\
102 & .240 & .340 & .825 & .004 & .896367 &47799&6257161\\
103 & .252 & .340 & .825 & 0 & .901126 &41583&884624\\
47 auxiliary & .340 & .395 & .889 & 0 & .900494 &2649&7071643770\\
\bottomrule
\end{tabular}
\end{center}
Rows 104 and 102 include $\beta(v-U)_+$ from
the proof of Claim~\ref{cl:perturb}. In the case $a=0$ we first split
the second variance interval at $U$. The correction is then
affine on each box and is rounded down at its corners.

To periodize the integrand, take $h=.092$, $N=320$,
$T=2\pi/h$, $x_k=kh$ and put
\[
 z_s(x)=(1+s)/2+i(1-s)x,\qquad
 \phi_X(x)=\E e^{z_s(x)X},\qquad \phi_Y(x)=\E e^{z_t(x)Y}.
\]
The minimum at $(1,1)$ is the geometric mean times
$e^{-|u|/2}$, where $u=(1-s)X-(1-t)Y-\zeta$. The periodization
of this last factor has Fourier coefficients
$1/(T(1/4+x_k^2))$. With $\theta=.35$ the sum of the nonzero
translates is at most
$(e^{\theta u}+e^{-\theta u})/(e^{\theta T}-1)$.
After multiplication by the geometric mean, each numerator
term has real parameters at most $.895,.455$ in some order.
As $H_{.895}(1)<1.445$, $H_{.455}(1)<.16$ and
$\theta|\zeta|<.01$, the expected contribution of the nonzero
translates is below $2e^{8.5}/(e^{23.9}-1)<10^{-6}$.
The real part of $H_{g+iy}(c)$ decreases with $|y|$ by the
logarithm formula. Summing $k^{-2}$ for $k>N$ now gives
\[
 \begin{aligned}
 H(1,1)\ge{}&
 \sum_{k=0}^{N}w_k\Re\left(e^{-i\zeta x_k}
      \phi_X(x_k)\overline{\phi_Y(x_k)}\right)
 -\frac{|\phi_X(x_N)\phi_Y(x_N)|}{\pi h N}-10^{-6},\\
 &w_0=2h/\pi,\qquad w_k=h/(\pi(1/4+x_k^2))\quad(k>0).
 \end{aligned}
\]

To bound the interpolation error on one side, consider
$b\in[b_0,b_1]$ and scale $\xi\in[c,d]$. For a fixed
frequency let $z=g+iy$, $G=1-dg$ and
$E=(G^2+c^2y^2)^{1/2}$. The denominator in the integral for
$H_z$ has modulus at least $\max(G,uE)$. Differentiation gives
\[
 |\partial_\xi^j H_z(\xi)|\le
 B_j=\frac{j!|z|^{j+2}}{\max((j+2)G^{j+1},E^{j+1})}
 \qquad(0\le j\le2).
\]
For the derivative of the log moment in $b$ use $B_*=B_0$ when
$a=0$. When $a=L-b$, the difference $H_z(\xi)-H_z(0)$ has
integrand $\xi z^3u^2/(1-\xi zu)$, so take
$B_*=\min\{B_0+|H_z(0)|,\ d|z|^3/\max(3G,2E)\}$. An upper bound for
$\Re H_z(\xi)$ is
\[
 M=\min\{H_g(d),\ \max(\Re H_z(c),\Re H_z(d))+(d-c)^2 B_2/8\}.
\]
Consequently the weighted moment has modulus at most
$A=\sqrt{w_k}\exp\max_{b=b_0,b_1}\{a\Re H_z(0)+bM\}$.
Successive linear interpolation in the two coordinates has
error at most
\[
 A\min\{2,(b_1-b_0)^2 B_*^2/8\}
 +A\min\{2,(d-c)^2(b_1B_2+b_1^2B_1^2)/8\}.
\]
This follows by the second derivative remainder in each
coordinate. Take the least inner product over the two sets of
four corners, subtract each interpolation error times the other
side's modulus bound, and subtract the two Fourier errors.
Bilinear interpolation uses nonnegative weights of sum one,
so this is a lower bound throughout the box. If it does not
exceed the target strictly, bisect the coordinate with largest
error contribution. Both halves include the dividing face.

The two programs \path{spectral54.py} and \path{spectrum64.py}
use elementary functions at scale $P=10^{36}$ and weighted vectors
at scale $Q=10^8$. We detail the allowances here since these
inner products are the only part of the Fourier calculation
that may use fixed-width integers.

\begin{itemize}
\item Machin's formula with $32$ terms of each alternating sum
encloses $\pi$ between adjacent multiples of $1/P$. Reduce
logarithms by powers of two to $[1,2)$ and arctangents by
reciprocals and subtraction of $\pi/4$. The reduced odd series
for $\operatorname{arctanh}$ and $\arctan$ use $50$ terms
with argument at most $1/2$ in modulus. Their remainders are
at most $4(1/2)^{101}/303$. The error in the squared argument
is below $3/P$, so the error in the odd power of degree $2j+1$
is at most $(1+4j)/P$ by induction. Including division, $30000/P$
covers rounding in each series. The binary exponent has modulus
at most $16$, giving an error below $10^7/P$ in either function.
Every nonzero vertex scale is at least $10^{-8}$, so the error
in each component of $H_z$ is below $2\cdot10^{-13}$.
\item For arguments below $-30$ replace the exponential by zero.
Otherwise the argument is at most $3$. Divide by $64$, use the
Taylor polynomial of degree $16$ and square six times. The initial
error is at most $2(1/2)^{17}/17!+100/P$, its amplification at
most $64(1.05)^{63}$ and the additional rounding at most
$6\cdot42^6/P$. An allowance of $10^{-11}$ suffices.
For sine and cosine the argument has modulus at most $10^5$.
Reduction by a multiple of $\pi/2$ gives modulus at most $.8$.
The polynomials of degrees $19$ and $18$, respectively, have
errors below $10^{-14}$ including rounding.
\item Integer square roots enclose $\sqrt{w_k}$ within $2/P$.
The errors in the real exponent and phase at a vertex are at
most $5\cdot10^{-11}+1/P$ each. Since the exponential derivative
is below $21$ and $\sqrt{w_k}<1/2$, the weighted complex error
is below $1/Q$ before rounding the two components. Rounding
adds at most $\sqrt2/Q$. We therefore add $3/Q$ to the modulus
and error bounds at each frequency. Derivative and tail bounds
are rounded outwards. For every integer vector the sum of the
squares is checked to be below $2^{63}$. Cauchy's inequality
then bounds the sum of the absolute products by $2^{63}$,
so a signed $64$-bit inner product is sufficient.
\end{itemize}

\phantomsection\label{pt:conddata}%
The additional calculation in Appendix~\ref{app:translations}
uses \path{cond68.json}. Its first part lists $89$ central
intervals. Each entry contains the six integers
$(10^6a,10^6b,10^8m_1,10^8m_2,10^9u_1,10^9u_2)$, a source index and a binary
tree. Only the parameters and tree
enter the comparison. A node beginning with zero has two children.
At a leaf the first triple gives $10^4 B$ and the two initial
offsets in hundredths. The next list specifies the strips.
Each strip gives its lower endpoint in units of $10^{-4}$, one
common strength or two strengths in hundredths, an offset in
hundredths and, for the norm test, a final parameter in thousandths.

When needed the last list at a leaf has the form
$[i,j,\delta,\mathcal C]$, with optional fifth entry
$[i_0,j_0,\delta_0]$. The first three parameters represent
$(r,t,D)=(i/100,j/100,\delta/1000)$, and the optional entry
gives the auxiliary test in the same units. An empty $\mathcal C$
requires only the initial regular comparison. Otherwise a leading
$1$ selects the common Gaussian comparison. Each remaining pair
specifies a mixture fraction in hundredths and the right endpoint
in millionths, with $-1$ denoting the theoretical upper endpoint.

The second part of \path{cond68.json} gives the three transfers.
The file \path{base/row7.json} is record $7$ of \path{strong.json}
in~\cite{Gauss}, revision \texttt{394d296}, counted from zero.
The one-column plan is record $0$ of block $163$ in
\path{base/inputs/offers.json}. The program \path{check68.py}
regenerates \path{ledger68.json}, and \path{audit68.py} scans
the knots directly. All $89$ trees are checked from the
distributed data.

For the local inequalities \path{base/enclosures.py} rounds outwards
on $10^{-30}\mathbb Z$. It uses integer square roots and the
exponential series through degree $32$ at $|x|/64\le1$, followed
by six squarings. For $\pi$ it takes $40$ terms of the alternating
series in $16\arctan(1/5)-4\arctan(1/239)$ and bounds each
remainder by the next term. For $0\le x\le8$ it uses
$\Phi(x)=\tfrac12+\phi(x)\sum_{k\ge0} \frac{x^{2k+1}}{(2k+1)!!}$ through
$k=160$, with symmetry for negative $x$. Each positive
series may stop earlier once the last term is at most one mesh
unit and all remaining ratios are at most $1/2$. One more copy
of the last term bounds the tail. Logarithms for the original
tree use the odd series for $2\operatorname{arctanh}z$ through
degree $119$, with $0\le z\le1/2$ after inversion if necessary
and an upper remainder of $2z^{119}$. The Mills ratio inequalities
follow from two supporting tangents straddling the minimum.

The files \path{base/inputs/lean/Walk.lean} and
\path{base/inputs/lean/H2D.lean} verify the clique exclusions,
the finite fixed point argument and the algebraic implications
of the two window tests. Some finite checks in~\cite{Pool} use
\texttt{native\_decide}. The graph limit and Fourier results
come from the cited sources. The Lean files do not cover
Claim~\ref{cl:truncate} or give a formal verification of
Theorem~\ref{thm:main}.

\section{The conditional improvement by Gaussian translations}
\label{app:translations}

Assume Grenfell's common law and local comparisons
\cite[Theorem~4.1 and Sections~5--7]{Gauss}, version~1.
To prove the remark we retain the function $F$ from
Section~\ref{sec:finish} and change only the prices in the
diagonal step. The \hyperref[pt:conddata]{data and rounding
rules} are given in Appendix~\ref{app:replay}.

\phantomsection\label{pt:criterion}%
Use the notation of~\cite[Section~2]{Gauss}, with row weight
$w$, column weights $m_1,m_2$ and pivot prices $A_1,A_2$.
Take $B_i=B_{m_i}(A_i)$ from the
\hyperref[pt:polygon]{support construction}, allowing larger
intercepts under interpolation. We check $A_i>m_iF(1)$ at both endpoints of each
two-column interval. Put $\Lambda=1.084087293140$.
Fix a limiting red degree fraction $d\in[1/2,1]$. For the
two-column intervals we use admissibility in the sense
of~\cite[Section~2]{Gauss}. On the final one-column interval
we can apply the walk inequality of Section~\ref{sec:plans}
directly. In either case it suffices to have active thresholds
strictly below $d,1-d$ and
$(A_1+B_1+A_2+B_2)/(w+m_1+m_2)<\Lambda$.
Indeed, Lemma~\ref{lem:descent} gives a uniform bound with $F$
for the remaining orders. After $r_i$ pivots of color $i$, the
weighted logarithm of the size of the surviving column is at most
$A_i(n-r_i)+B_i n+O(1)$. Adding $A_i r_i$ cancels the dependence
on $r_i$. This inequality is therefore the criterion
of~\cite[Lemma~2.1]{Gauss} at $x=1/2$ with height $\Lambda/2$
for two active columns. If the limiting degree lies in the
one-column interval, substitution into the walk inequality gives
the same conclusion as in the last paragraph of the proof of
Lemma~\ref{lem:descent}. Interchanging colors covers $d<1/2$.

We now spell out what the common law supplies for two active
columns, normalized to $w=1$. A sequence witnessing
failure gives densities $\delta_i\ge p_i$ and a probability
space carrying a standard Gaussian sequence $\xi$, a centered
Gaussian pair $G=(G_1,G_2)$ with nonnegative covariance, and a
Poisson measure $N$ of intensity $\nu$. The three objects
$\xi,G,N$ are independent. The regular terms are
$R_i=Q_i(\xi)+G_i$, where the $Q_i$ are centered Gaussian
quadratic forms as in~\cite[Theorem~4.1]{Gauss}.
For a nonnegative mark function $h$ with $M(h)<\infty$ write
\[
 Z(h)=\int h\,d(N-\nu),\qquad
 M(h)=\int(e^h-1-h)\,d\nu,\qquad
 dP_h=e^{Z(h)-M(h)}\,dP .
\]
The jump functions $x_1,x_2$ satisfy $M(x_1+x_2)<\infty$.
The full scores $R_i+Z(x_i)$ satisfy
$\E\exp\big(R_1+R_2+Z(x_1+x_2)\big) \le\delta_1^{-m_1}\delta_2^{-m_2}$.
Consequently, writing $v_i=\operatorname{Var}G_i$, we have
$\tfrac12(v_1+v_2)\le -\sum_{j=1}^2m_j\log\delta_j \le -\sum_{j=1}^2m_j\log p_j$.
Here the Gaussian covariance is nonnegative and the remaining
independent centered terms have exponential moments at least
one by Jensen's inequality.

Let $I_i=I_i(\xi,G,N)$ be the conditional probability of color $i$.
We have $I_1+I_2=1$. Write $I_i^z=I_i(\xi+z,G,N)$ for any
finitely supported shift $z$. For a test of color $i$ at rational
strength $0\le t<1$, set $j=3-i$, $b=x_i+tx_j$ and
$T=R_i+tR_j$. Choose upper bounds
\[
 D_i\ge e^{-A_i}\delta_i^{-m_i},\qquad
 K\ge m_j K_{\delta_j}(t),\qquad
 J\ge \max\{K,m_j J_{\delta_j}(t)\}.
\]
The common law hypothesis gives the three estimates
\[
 \begin{aligned}
 \E[I_i^z e^{T+Z(b)}]   &\le D_i e^J,\\
 \E[I_i^z e^{T+Z(x_i)}] &\le D_i e^K,\\
 \E_{P_g}[I_i e^T]      &\le D_i e^{J-M(b)}
                  \qquad(g\ge b,\ M(g)<\infty).
 \end{aligned}
\]
The first two tests translate the same color probabilities.
The ordered test in the last line uses their original values.
This simultaneous choice is the additional input beyond
Section~\ref{sec:limit}. Once the test and the variances are
fixed, the prices and costs enter the local comparisons
of~\cite[Sections~5--7]{Gauss} only through $D_i e^K$ and
$D_i e^J$. Preserving both products therefore also preserves
their difference in the mixture comparison.

Write $\widehat K(p,t)$ for the grid bound on $K_p(t)$ at
density $\floor{1000p}/1000$. We use $t^2$ times the normalized
bound at the first listed argument at least $t$. For this
calculation the grid also includes $.39$ and $.40$.

To sharpen the regular cost, take $0<p<r<1$ and
$0<t<z=tr(1-p)/(p(1-r))<1$, and put
$f(y)=-y-\log(1-y)$. Then $K_p(t)\le K_r(z)\le \frac{f(z)}{f(t)}K_r(t)$. The
first inequality is Claim~\ref{cl:dilute}. For the second,
$f(z\theta)/f(t\theta)$ is the weighted mean of $(z/t)^h$,
$h\ge2$, with weights proportional to $(t\theta)^h/h$.
For $0<\theta\le1$ its derivative with respect to $\log\theta$
is the covariance of $h$ and $(z/t)^h$, which is nonnegative
since both increase with $h$. The series converge with their
derivatives since $z<1$. Hence
$f(z\theta)\le f(t\theta)f(z)/f(t)$, also at $\theta=0$.
The same factor bounds $z^2/t^2$. Apply these inequalities
to each selection in Section~\ref{sec:rates} and take the supremum.

Let $\overline K(p,t)$ be the minimum of $\widehat K(p,t)$,
the bounds $f(z)\widehat K(r,t)/f(t)$ for the next five grid
densities $r\le.620$ with $z<1$, and the bounds of
Claim~\ref{cl:rotation} with both endpoints in $[.379,.620]$.
We use the endpoint pairs specified in Appendix~\ref{app:replay}.
At each endpoint we interpolate the normalized cost between
consecutive positive arguments when possible. At $t=0$ both costs
vanish.

We next divide the possible variances into rectangles.
Fix an interval $[a,b]$ of red degree fractions. Set
$\eta=10^{-8}$ and, for $d\in[a,b]$, put
\[
 (p_1,p_2)=(d-\eta,1-d-\eta),\qquad
 (p_1^*,p_2^*)=(a-\eta,1-b-\eta).
\]
The thresholds are strictly below the corresponding degree
fractions. We check $-2\sum_jm_j\log p_j^*\le8$ on every
two-column interval. Hence it suffices to exclude the whole
variance square $[0,8]^2$.

We partition $[.500,.5225]$ into $89$ closed intervals with
disjoint interiors. On each interval we fix the column weights
$m_1,m_2$ and two parameters $u_1,u_2$, and set $D_i=e^{-u_i}$.
The same subdivision of the variance square will serve every
degree in this interval.
At both degree endpoints choose $A_i$ by rounding an upper
bound for $u_i-m_i\log p_i$ up to a multiple of $1/S$.
Interpolate $A_i$ linearly. Convexity of $-\log$ gives
$e^{-A_i}\delta_i^{-m_i}\le D_i$ throughout the interval.
For a test of color $i$, take upper bounds for
\[
 m_j\overline K(p_j^*,t),\qquad
 \max\{m_j\overline K(p_j^*,t),m_jJ_{p_j^*}(t)\},
 \qquad j=3-i,
\]
rounded up to multiples of $10^{-18}$. Both costs suffice since
$\delta_j\ge p_j\ge p_j^*$.

We apply the local comparisons of~\cite[Sections~5--7]{Gauss}
with these parameters. Starting with $[0,8]^2$, we recursively
bisect the longer side of a rectangle, taking the first coordinate
in a tie. Both children include their common boundary. At each leaf
we first test the two extreme allocations of the initial loss.
If necessary we then cover successive strips of decreasing
total loss and finish with the mixture comparison. Each test
uses the four variance corners. On a strip we also test both
extreme allocations at each end of the strip. The affine bounds
in the finite inequalities appendix of~\cite{Gauss} make the gap
concave in the variances and separately concave in the allocation.
For the mixture comparisons we give the refined bounds below.
All statements on a rectangle refer to the same limiting law.

On each rectangle we use the following comparisons from
\cite[Sections~5--7]{Gauss}. Write $r_1=r,r_2=t$, $0\le r,t\le.40$,
$j'=3-j$ and $b_j=x_j+r_j x_{j'}$. Set
\[
 V_j=(v_j+r_j^2 v_{j'})/2,\quad
 s^2=(1-t)^2v_1+(1-r)^2v_2,\quad
 a_1=D/2,\quad a_2=-D/2 .
\]
We normalize the two prices as
$U_j=D_j\exp(a_j-V_j+K_j)$ and $W_j=D_j\exp(a_j-V_j+J_j)$,
where $K_j,J_j$ are the two cost bounds for test $j$. For $s>0$
write
\[
 f_s(A,B')=e^A\Phi(-s/2-(A-B')/s)+
              e^{B'}\Phi(-s/2+(A-B')/s).
\]
At zero use $\min(e^A,e^{B'})$. Write $F_0$ for a positive
affine lower bound for $f_s(a_1,a_2)$ as a function of $s^2$
on a rectangle used in the mixture comparison. Such a bound
is obtained by a tangent, since the derivative in $s^2$ is
$-\phi(s/2)e^{-D^2/(2s^2)}/(2s)$ and is increasing for
$s^2\ge D^2$. We check $s^2>D^2$ for these tangents.

Write $C_j^0$ for the positive semidefinite operator defining
the quadratic term in the convention of~\cite[Section~5]{Gauss}.
For $f_0^*(c)=-c-\log(1-c)$ set
\[
 q=\tfrac12\sum_j\operatorname{tr} f_0^*(C_j^0),\quad
 q_j=\tfrac12\operatorname{tr} f_0^*(C_j^0+r_j C_{j'}^0),
 \quad Q=q_1+q_2 .
\]
In particular $q\le Q$. These traces are the corresponding log
moments. The initial comparison with $r=t=.40$ bounds both
$Q$ and $\sum_j M(b_j)$ by $B$ for all strengths up to $.40$.
For this comparison replace $s$ by $\max(s,.37)$ and exclude
both allocations $(B,0),(0,B)$ in the upper sum
$\sum_j W_j e^{-y_j}$. As the offsets at the two allocations
can differ, one uses the log concavity of $\Phi$ in
\cite[Section~5]{Gauss} to interpolate the two threshold
comparisons. If $B=0$ we are done. Otherwise the strip tests
of~\cite[Section~6]{Gauss} start at $2B$ and lower the upper
bound on the remaining total loss. Denote the last bound by $T$.
The quantity needed below is $q+\sum_j M_s(x_j)\le T$, where
the subscript denotes restriction to small marks. This follows
since each strip uses nonnegative strengths and the unmixed
moments are no larger than the mixed ones.

Fix the primary strengths, offset and the entire increasing list
of mixture fractions before forming the partition. In the rest
of this calculation $d$ denotes a mixture fraction and
$a=1-d$, $k=a/d$. Let $B_0=\max(b_1,b_2)$ and call a mark
small when $B_0\le M_*$.
Choose the largest applicable threshold in the table below,
where $c$ bounds both strengths and $d_{\max}$ bounds all
fractions. At equal thresholds take the smaller applicable $c$.
For an empty list the largest fraction is zero.
\begin{center}\small
\begin{tabular}{@{}rrrrr@{}}
\toprule
$c$&$M_*$&$d_{\max}$&$10^6\tau$&Scalar boxes\\
\midrule
.40&9 &.44&1236&2520\\
.40&11&.39&201&3312\\
.29&11&.44&201&4665\\
.27&13&.40&32&3116\\
\bottomrule
\end{tabular}
\end{center}
Let $\psi(y)=e^y-1-y$. On large marks
$(1+B_0)/\psi(B_0)\le(1+M_*)/\psi(M_*)<\tau$ by differentiation.
Since $M(B_0)\le\sum_jM(b_j)\le B$, restricting all tests
to no large points incurs a factor at most $E_0=e^{\tau B}$.
The color sees the same large-mark configuration throughout.

Write $x_j^*=M_s(x_j)$, $z_j^*=M_s(b_j)$, $m=\sum_j x_j^*$,
$z=\sum_j z_j^*$ and $X=am+dz$. Then $0\le m\le X\le z\le B$,
$q+m\le T$ and $q\le Q\le B$.

To estimate the affinity of the two Poisson mixtures, set
$x=\max(x_1,x_2)$ on the small marks and define
\[
 e^{G_*}=ae^x+de^{B_0},\qquad u_j=1-e^{x_j-G_*},\qquad
 e^{g_j}=e^{G_*}(1+ku_j).
\]
Thus $ae^{x_j}+de^{g_j}=e^{G_*}$ and $g_j\ge B_0$. Put
$d\lambda=e^{G_*}d\nu$, $L_y=dP_y/dP_{G_*}$ and
$Z'_j=aL_{x_j}+dL_{g_j}$. Define
$A'_j=\int_{\rm small}\frac{k u_j^2}{(\sqrt{1+ku_j}+\sqrt{1-u_j})^2}\,d\lambda$
and $Y=A'_1+A'_2$.
Put $h_\circ=.23$. We prove $Y\le C_d X$ with $C_d=\xi_d a/(2d)$, where
\[
 \xi_d=
 \begin{cases}
 1.0005/(1+d h_\circ^2)&\text{if }h_\circ\le\min(r,t),
                                     \ \max(r,t)\le.29,\\
 1.003&\text{otherwise}.
 \end{cases}
\]

We prove the required inequality pointwise. For $b=B_0>0$
put $y=(1-x/b)/c$ and $v=1-cy$. Then
$\min x_j\ge yb$ and $0\le y\le1/(1+c)$. At fixed $b,x$,
decreasing the smaller mark to $yb$ increases the left integrand,
since $u/(\sqrt{1+ku}+\sqrt{1-u})= d(\sqrt{1+ku}-\sqrt{1-u})$ is increasing in $u$.
Write
\[
 p=e^{-cyb},\quad p'=e^{(y-1)b},\quad H_0=ap+d,\quad u'_1=1-p/H_0,\quad u'_2=1-p'/H_0.
\]
For $0\le v\le1$ write $N(v,b)=e^{-b}\psi(vb)/b^2$.
In the first case of the formula for $\xi_d$,
$\min(b_1,b_2)\ge b(y+h_\circ v)$ since $v\ge y$.
Take $N_*=aN(y,b)+dN(y+h_\circ v,b)$ in this case and
$N_*=N(y,b)$ otherwise. After division by $b^2e^b$ it suffices
to check
\[
 2H_0\sum_{j=1}^2
 \frac{(u'_j/b)^2}{(\sqrt{1+ku'_j}+\sqrt{1-u'_j})^2}
 \le\xi_d\big\{aN(v,b)+dN(1,b)+N_*\big\}.
\]
At zero the original integrands vanish. For small $b$ the squared
denominators are at least $4-2u'_j$ since $k\ge1$, and
$u'_1\le cyb$, $u'_2\le(1-y)b$. Put $E=(cy)^2+(1-y)^2$.
We have $E\le1$, $v^2+y^2=E+2(1-c)y$ and $N(v,b)\ge e^{-b}v^2/2$.
In the first case $a(v^2+y^2)+d(1+(y+h_\circ v)^2)\ge(1+dh_\circ^2)E$, since
$1-v^2+h_\circ^2v^2\ge h_\circ^2$.
It is enough to use $e^{1/4000}/(1-1/8000)<1.0005$ for
$b\le1/4000$ in this case. In the other case use
$e^{1/600}/(1-1/1200)<1.003$ for $b\le1/600$.

For larger $b$ the four rows are checked by \path{scalar59.py}.
The stronger version uses \path{scalar68.py}, with $3947$ and
$7070$ additional boxes for $c=.27,.29$, respectively.
For the enclosures, $(1-e^{-vb})/b$ increases with $v$ and
decreases with $b$, as does
$N(v,b)=\int_0^v(v-t)e^{-(1-t)b}\,dt$ for $0\le v\le1$.
The square root sum is concave in $u'_j$, so a lower bound
comes from the endpoints. The cost in braces increases with
$d$, whereas the stronger $\xi_d$ decreases. Opposite endpoints
therefore give lower bounds for their product.

The unit vector projection in~\cite[Section~7]{Gauss} gives
$\E_{P_{G_*}}\sqrt{Z'_j}\ge L(A'_j)$ with $L(0)=1$ and
$L'(y)=-\frac{e^{-y/(2a)}+e^{-y/(2d)}}{2\sqrt{ad}} \sin\frac{y}{2\sqrt{ad}}$.
Write $c_0=2-4ad$, $b_0=3c_0/2$. Since $e^{-v}\le1/(1+v)$,
$\frac{e^{-y/(2a)}+e^{-y/(2d)}}2 \le1-\frac{y(1+y)}{4ad+2y+y^2} \le1-\frac{y}{4ad+c_0y}$.
The last step uses $(1-4ad)y^2\ge0$. Use $\sin v\le v$ and
replace $4ad+c_0y$ in the correction by $4ad+c_0 A$ for
$0\le y\le A$. Integration yields
$1-L(A)\le\frac{A^2}{4ad} \left(1-\frac{A}{6ad+b_0 A}\right)$. The Poisson
second moment formula justifies exhaustion of the
finite windows. Put $\mathcal H=1-\E_{P_{G_*}}\sqrt{Z'_1Z'_2}$.
The $L^2$ triangle inequality through the constant one, followed
by Cauchy's inequality twice, gives
\[
 \begin{aligned}
 4ad\,\mathcal H
 &\le\left(\sum_j A'_j\sqrt{1-A'_j/(6ad+b_0A'_j)}\right)^2\\
 &\le Y\left(Y-\sum_j\frac{(A'_j)^2}{6ad+b_0 A'_j}\right)
 \le Y^2\left(1-\frac{Y}{12ad+b_0Y}\right).
 \end{aligned}
\]
The last expression increases with $Y\ge0$. Using $Y\le C_d X$
and then the left endpoint $L_d$ of the interval for $X$ gives
$\mathcal H\le H_d(X)=\frac{\xi_d^2aX^2}{16d^3} \left(1-\frac{C_d L_d}{12ad+b_0 C_d L_d}\right)$.
In particular $\sqrt{H_d(X)}$ is linear in $X$ on this interval.

We now apply two regular tests to the same set of marks.
Put $h_B=(1-e^{-B})/B$, $\widehat U_j=E_0U_j/F_0$ and
$\widehat W_j=E_0W_j/F_0$. Choose uniform positive $g,\ell,w',C$
and nonnegative $\Delta$ on the rectangle so that
\[
 \begin{aligned}
 g&\le1-\sum_j\widehat U_j,&
 \Delta&\ge\sum_j(\widehat W_j-\widehat U_j),\\
 \ell&\le h_B\min_j\widehat U_j,&
 w'&\le h_B\min_j\widehat W_j,\qquad
 C\ge4\phi(s/2)/(s F_0).
 \end{aligned}
\]
The corner bounds suffice since $U_j,W_j$ and $W_j-U_j$
are nonnegative multiples of exponentials of affine functions
and $F_0$ is positive and affine. Lower bounds for the individual
prices use the minimum of the numerator and maximum of the
denominator separately.

For a lower bound $s_0>0$ on $s$, let $P$ and $R$ be loss
bounds in~\cite[Section~5]{Gauss} at $h=0$ and $h=\min(r,t)$,
respectively. Explicitly, a sufficient loss $p$ at $h$ satisfies
for every $y\in\mathbb R$, with $\mathcal R=\Phi/\phi$,
\[
 (1+p)\mathcal R(-s_0/2-y)+(h^2+p)\mathcal R(-s_0/2+y)
 \ge (1-h)^2/s_0 .
\]
Two \hyperref[pt:conddata]{supporting lines} certify this inequality.
The translated regular test and
the ordered test of~\cite[Section~7]{Gauss} give
\[
 e^{-Pm}\le\sum_j\widehat U_j e^{-q_j}\le1-g-\ell Q,
 \qquad e^{-Rq}\le\sum_j\widehat W_j e^{-z_j^*}
                      \le1-g+\Delta-w'z.
\]
Taking logarithms in the first comparison gives $Pm\ge G+EQ$,
where $G=g+g^2/2$ and $E=(1+g)\ell$. The second gives
$g\le Rq+\Delta-w'z$.

For a second bound on the regular test, let
$\gamma(s)=\phi(s)/s-\Phi(-s)$. For nonnegative small marks,
writing $Z_s$ for the compensated integral on this set, we claim
\[
 \begin{aligned}
 \E f_s(A+Z_s(x_1),B'+Z_s(x_2))
 \ge{}& f_s(A,B')\\
 &-\gamma(s)\{e^A(e^{x_1^*}-1)+e^{B'}(e^{x_2^*}-1)\}.
 \end{aligned}
\]
Indeed, for $v=s/2+(A-B')/s$, the second derivative in $A$
divided by $e^A$ equals $\Phi(-v)-\phi(v)/s$. Its derivative
in $v$ is $(v/s-1)\phi(v)$, so its minimum is $-\gamma(s)$.
The other coordinate satisfies the same inequality, and the
mixed derivative is nonnegative. For a jump in both coordinates,
the increment after subtracting its linear part is therefore
at least the sum of the two separate bounds obtained by integrating
twice, namely $-\gamma(s)\sum_j e^{a_j'}\psi(x_j)$ with
$(a_1',a_2')=(A,B')$. On a bounded finite window multiply the
intensity and compensator by $v'\in[0,1]$. Differentiating the
Poisson series bounds the derivative of the expectation below by
$-\gamma(s)\sum_j e^{a_j'}x_j^* e^{v'x_j^*}$. Integration proves
the claim. The compensated integrals converge in $L^2$ under
exhaustion, and bounded small jumps give bounded second moments
of the exponentials.

Now $\gamma'(s)=-\phi(s)/s^2$ and $\gamma(s)>0$. In the same
translated regular comparison, take $(A,B')=(D/2,-D/2)$ and
use $e^{x_1^*}+e^{x_2^*}-2\le e^m-1$. With
$C_*=\gamma(s_0)e^{|D|/2}/\min F_0$ we obtain
$g+\ell Q\le C_*(e^m-1)$. Since $\log(1+y)\ge y/(1+y/2)$
for $y\ge0$ and $Q\le B$,
$m\ge\frac{g}{C_*+g/2} +\frac{\ell C_*Q}{(C_*+g/2)(C_*+(g+\ell B)/2)}$. We may
thus replace $(P,G,E)$ by $1$ and the two coefficients
on the right, taking both from the same inequality. The calculation
does so when $(1+g/2)(C_*+g/2)<P$, except on the degree interval
$[.505250,.505500]$, where it retains the first bound.

For the regular test alone we may choose $r_0,t_0\le.40$ and
$D_0$ afresh, all rational with nonnegative strengths. The regular
marks remain $x_j$ and hence the partition, factor $E_0$, $m$
and $q$ do not change. The initial bound $B$ applies to the new
mixed moment $Q_0$ as well. Recompute the regular comparison
with its own affine lower bound and denote the result by
$P_0m\ge G_0+E'_0Q_0$. When the auxiliary parameters are absent,
use the primary ones. No equality between $Q_0$ and $Q$ is needed.

Put $h_0=\min(r_0,t_0)$ and $v_0=\min(1,2\sqrt T)$. Expanding
$f_0^*$ in the trace formula gives
$Q_0-q\ge \frac{h_0^2}{4} \sum_j\operatorname{tr}((C_j^0)^2)$. Indeed the
ordered eigenvalues of a positive operator cannot
decrease upon adding another positive operator, and the cross
trace in degree two is nonnegative. The series have nonnegative
terms. From $q\le T$ and $f_0^*(c)\ge c^2/2$ each eigenvalue
of $C_j^0$ is at most $v_0$. For $0\le c<1$ the estimate
$f_0^*(c)\le c^2/2+c^3/(3(1-c))=\frac{c^2(3-c)}{6(1-c)}$
gives $Q_0\ge\chi q$, where
$\chi=1+3h_0^2(1-v_0)/(3-v_0)$. At $v_0=1$ use $Q_0\ge q$.
Thus $P_0m\ge g_1+\ell_1q$ with $g_1=G_0$ and
$\ell_1=\chi E'_0$. If $g_1>P_0\min(B,T)$ we are done.
Otherwise $P_0>0$ and $m\ge m_0=g_1/P_0$.

We eliminate the remaining moments in terms of $X$.
For a fixed mixture fraction $d$, set
\[
 b_d=1-d-dR/w',\qquad e_d=(1-d)T+d(\Delta-g)/w'.
\]
We check $b_d>0$ whenever it is used. From the ordered comparison,
$m\le T-q$ and the auxiliary regular test we obtain
\[
 m_0\le X\le\min(B,e_d),\qquad
 q\le\min\{(P_0X-g_1)/\ell_1,(e_d-X)/b_d\}.
\]
The primary regular test gives $Q\le Q_{\max}(X)=\max\{0,\min(B,(PX-G)/E)\}$.
If $P=0$, the test already contradicts $G>0$.

Let $p=(w'-\ell)_+$ and $\ell_m=\ell/h_B$. Both prices are
at least $\ell_m$, and $\widehat W_j\ge(\ell+p)/h_B$. Hence
\[
 \begin{aligned}
 D_m&=\sum_j\big[a\widehat U_j(1-e^{-x_j^*})
                     +d\widehat W_j(1-e^{-z_j^*})\big]\\
 &\ge\ell_m\big[X-(am^2+dz^2)/2\big]+dpz\\
 &\ge S_d(X):=\ell_m\left[X-\tfrac12
           \left(X^2+\frac ad(X-m_0)^2\right)\right]+dpX .
 \end{aligned}
\]
For the first inequality use $1-e^{-x}\ge x-x^2/2$ on the
common part and $1-e^{-x}\ge h_B x$ on the excess. The second
uses $am^2+dz^2=X^2+(a/d)(X-m)^2$ and $m_0\le m\le X\le z$.
In the ordinary mixture, the affinity comparison
of~\cite[Section~7]{Gauss} now requires $g\le Rq+d\Delta+CH_d(X)-S_d(X)$.
Indeed the lower bound before normalization is
$e^{-Rq}(F_0-4\phi(s/2)\mathcal H/s)$, and the normalized
upper bound is at most $1-g+d\Delta-D_m$.
Substitute the two affine upper bounds for $q$. On either side
of their crossing the right side is convex, so only the endpoints
and an interior crossing need be tested.

For the comparison that translates the regular term alone let
$X'_j$ be the Gaussian likelihoods relative to the common covariance
of~\cite[Sections~6--7]{Gauss}. Write
\[
 h=\min(r,t),\qquad u=\min(1,2\sqrt{1.16T}),\qquad
 \alpha=\frac{1-h}{1-hu},\qquad
 \kappa=\frac{\alpha^2(3+u)}{4(3-u)} .
\]
The generalized eigenvalue comparison there gives $0\le c<1$,
$c\le u$ and $0\le b\le\alpha c$ in each direction. Its contribution
to the negative log affinity is at most
\[
 \tfrac14\sum_{k\ge2}(1-2^{1-k})b^k/k
 \le\tfrac{\alpha^2}{4}\big(f_0^*(c)-c^2/4\big)
 \le\kappa f_0^*(c)/2 .
\]
The last inequality uses the preceding upper bound for $f_0^*(c)$
and the monotonicity of $(3+c)/(3-c)$. Summation gives
$\sum_j(1-\E\sqrt{X'_j})\le\kappa Q$. Replacing $Z'_j$ by
$aL_{x_j}+dL_{g_j}X'_j$ therefore costs at most
$(d+\sqrt{2dH_d})\kappa Q$ in additional affinity loss, by the
conditional independence comparison of~\cite[Section~7]{Gauss}.

The same test earns the further discount
\[
 \begin{aligned}
 D_q&=\sum_j(1-e^{-q_j})
       \big[a\widehat U_j e^{-x_j^*}+d\widehat W_j e^{-z_j^*}\big]\\
 &\ge e^{-B}\{\ell(1+B-X)+dp\}Q .
 \end{aligned}
\]
Indeed
$ae^{-x_j^*}+de^{-z_j^*}\ge ae^{-m}+de^{-z} \ge e^{-X}\ge e^{-B}(1+B-X)$.
Consequently failure requires
\[
 \begin{aligned}
 g&\le d\Delta+CH_d(X)-S_d(X)+Q_{\max}(X)J_d(X),\\
 J_d(X)&=\max\{0,C\kappa(d+\sqrt{2dH_d(X)})
                    -e^{-B}[\ell(1+B-X)+dp]\}.
 \end{aligned}
\]
To the left of $X=(G+BE)/P$, both factors in the product are
nonnegative, increasing and convex. Their product is convex
there. To the right $Q_{\max}=B$ and the product is again convex.
The remaining terms form a convex quadratic. We check the two
endpoints and the dividing point whenever it lies in the interval.

To cover the entire range of $X$, start at $m_0$ and take $L_d$
to be the left endpoint of each
successive interval for $X$. If a test excludes its interval
and a counterexample remains, the actual $X$ must exceed its
right endpoint. Since the partition was fixed, $z\ge m$ implies
that $X=(1-d)m+dz$ cannot decrease when we pass to the next
fraction. Start the next interval at the preceding right endpoint.
The last interval ends at $\min(B,e_d)$. If this is below the
starting point there is already a contradiction. This proves
that the finite tests exhaust all cases.

The $89$ trees have $44221$ terminal rectangles. Of these, $1088$
end before the mixture stage, $538$ require only the regular test,
$12503$ use the ordinary mixture and $30092$ use the common
Gaussian covariance. In $9332$ rectangles a separate auxiliary
test is used. The table gives lower bounds for the strict gaps
after outward rounding.
\begin{center}\small
\begin{tabular}{@{}lrr@{}}
\toprule
Comparison & Tests & Lower bound\\
\midrule
Initial loss & $353768$ & $2\cdot10^{-10}$\\
Common color & $703064$ & $2\cdot10^{-10}$\\
Tilted norm & $328688$ & $8\cdot10^{-10}$\\
Single regular test & $538$ & $10^{-7}$\\
Ordinary mixture & $368332$ & $3\cdot10^{-7}$\\
Common Gaussian covariance & $815472$ & $3\cdot10^{-8}$\\
\bottomrule
\end{tabular}
\end{center}
The initial and strip comparisons count the extreme allocations
separately at each corner and, for strips, at each strip endpoint.
The last two counts are evaluations of the piecewise convex
bounds. All six lower bounds are positive, so the comparisons
exclude failure throughout the square.

For $d\in[.5225,.620]$ we reuse one of the comparisons
in~\cite{Gauss}. We adjust the pivot prices to compensate exactly
for the changes in the two costs. The original comparison covers
$[.510,.512]$ and has parameters
\[
 (m_1^0,m_2^0)=(2.51130,1.93887),\qquad
 (u_1,u_2)=(.8854224,.8052665).
\]
Here $p_1^0=.510-\eta$ and $p_2^0=.488-\eta$. The original
costs are $K_j^0(t)=m_j^0\widehat K(p_j^0,t)$ and
$J_j^0(t)=m_j^0J_{p_j^0}(t)$.
The certificate checks $J_j^0(t)\ge K_j^0(t)$ at all strengths
used and verifies all $272$ terminal rectangles of the original
tree. We use the following new intervals and weights.
\begin{center}\small
\begin{tabular}{@{}lrr@{}}
\toprule
$[a,b]$ & $10^8m_1$ & $10^8m_2$\\
\midrule
$[.5225,.530]$ & 262594332 & 181377812\\
$[.530,.560]$  & 269762697 & 162474467\\
$[.560,.620]$  & 300857937 & 125391088\\
\bottomrule
\end{tabular}
\end{center}
For each column $j$ choose $e_j\ge0$ to bound both
$m_j\overline K(p_j^*,t)-K_j^0(t)$ and
$m_jJ_{p_j^*}(t)-J_j^0(t)$ at every strength used by the
tests of color $i=3-j$. There are
$32$ and $26$ positive strengths in the two directions, hence
$3\cdot2(32+26)=348$ comparisons. Round $e_j$ up to a multiple
of $1/S$. Increase the two endpoint prices $A_i$ above by $e_j$
and interpolate as before. We may now take $D_i=e^{-u_i-e_j}$,
$K=K_j^0(t)+e_j$ and $J=J_j^0(t)+e_j$.
Both $D_i e^K$ and $D_i e^J$ agree with their original values.
The same tree therefore excludes failure for the new plan. The
original scalar calculation for this tree uses $2149$ boxes.

It remains to check the \hyperref[pt:criterion]{diagonal criterion}.
For each two-column interval compute both support intercepts at
its endpoints and interpolate them linearly. The support
inequalities persist, and the denominator $1+m_1+m_2$ is
constant. Hence only the two endpoints need to be checked.
For $d\in[.620,1]$ we use the one-column plan from
Claim~\ref{cl:old} with active threshold $.619999989998$,
$w=.041413267262$, $(m_1,m_2)=(1,0)$ and
$(A_1,A_2)=(.548163129795,.035707682231)$.
The second pivot cost is bounded by $nA_2$ and $B_2=0$.
The admissibility inequality in Section~\ref{sec:plans} applies
on this interval.

The largest of the $2(89+3)+1=185$ budgets occurs at $d=.504562$,
the left endpoint of $[.504562,.504625]$. This is record $28$
of the central list, numbered from zero. Here
\[
 \begin{aligned}
 (m_1,m_2)&=(2.35181,2.2402365),\\
 (u_1,u_2)&=(.868872201,.820415901),\\
 (SA_1,SA_2)&=(2477662103496,2393763295811),\\
 (SB_1,SB_2)&=(615417897075,575423256916).
 \end{aligned}
\]
The two supports attain their unrounded maxima at knots
$12552/51200$ and $12352/51200$. The direct scan makes
$18566230$ comparisons and gives the same maximum
$\rho=1010377758883/932007750000$. Hence
$\Lambda-\rho=367/186401550000000000>0$. By the diagonal
criterion and a geometric bound on the tail of the exponential series,
\[
 \limsup_{n\to\infty} R(n,n)^{1/n}\le e^\Lambda
 \le\sum_{j=0}^{39}\frac{\Lambda^j}{j!}
      +\frac{\Lambda^{40}}{40!(1-\Lambda/41)}
 <2.956739949997<2.95674 .
\]
This proves the remark under the stated common law and local
Gaussian translation estimates.

\end{document}